\documentclass{article}
\usepackage[T1]{fontenc}
\usepackage[utf8]{inputenc}
\usepackage[spanish,es-noshorthands,english]{babel}
\usepackage{amssymb}
\usepackage{amsmath}
\usepackage{amssymb}
\usepackage[mathscr]{euscript}
\usepackage{amsthm}
\usepackage{mathtools}
\usepackage{csquotes}
\usepackage{graphicx}
\usepackage{array}
\usepackage{enumitem}
\usepackage{tikz-cd}
\usepackage{placeins}
\usepackage[colorlinks=true,linkcolor=blue]{hyperref}
\hypersetup{
    colorlinks,%
    citecolor=black,%
    filecolor=black,%
    linkcolor=black,%
    urlcolor=black
}

\setlist[enumerate,1]{label={\normalfont(\alph*)},ref={(\alph*)}}

\usetikzlibrary{
  calc,
  matrix,
  positioning,
  decorations.pathreplacing,
  arrows,
  arrows.meta,
  shapes,
  backgrounds}

\newtheorem{teor}{Theorem}[section]
\newtheorem{prop}[teor]{Proposition}
\newtheorem{coro}[teor]{Corollary}
\theoremstyle{definition}
\newtheorem{defi}[teor]{Definition}
\newtheorem{ejem}{Example}
\theoremstyle{remark}
\newtheorem{nota}{Remark}

\newcommand\func[1]{\mathbf{#1}}
\newcommand\id[1]{1_{#1}}

\tikzset{
  copo/.style={draw,circle,inner sep=1.5pt},
  corto/.style={shorten >= 3pt,shorten <= 3pt},  
  texto/.style={draw=none,inner sep=2pt},
  mimat/.style={
    matrix of math nodes,
    ampersand replacement=\&,
    text width=3.4em,
    text height=1.3em,
    text depth=0.6em,
    align=center
    }
}

\tikzset{
  ar/.style={-{Stealth[length=4pt]}, shorten <=3pt, shorten >=3pt},
  tr/.style={dashed, -{Stealth[length=3pt]}, gray, shorten <=9pt, shorten >=9pt},
  edge/.style={densely dotted, gray},
  v/.style={font=\footnotesize, inner sep=1.5pt, fill=white}
}

\newcommand\RankTwoTube[5]{%
\begin{tikzpicture}[x=1.05cm, y=1.0cm]
\draw[edge] (0,-0.35) -- (0,3.6);
\draw[edge] (4,-0.35) -- (4,3.6);

\node[v] (a0) at (0,0) {#2};  
\node[v] (a2) at (2,0) {#3};  
\node[v] (a4) at (4,0) {#2};
\node[v] (b1) at (1,1) {1111}; 
\node[v] (b3) at (3,1) {1111};
\node[v] (c0) at (0,2) {#5};  
\node[v] (c2) at (2,2) {#4};  
\node[v] (c4) at (4,2) {#5};
\node[v] (d1) at (1,3) {2222}; 
\node[v] (d3) at (3,3) {2222};
\node at (1,3.75) {$\vdots$}; 
\node at (3,3.75) {$\vdots$};

\foreach \s/\t in {a0/b1, b1/a2, a2/b3, b3/a4,
  b1/c2, c0/b1, c2/b3, b3/c4,
  c0/d1, d1/c2, c2/d3, d3/c4}
{
\draw[->,corto] 
  (\s) -- (\t);
}

\foreach \s/\t in {a2/a0, a4/a2, b3/b1, c2/c0, c4/c2, d3/d1}
{     
  \draw[tr] 
    (\s) -- (\t);
}  

\node[font=\small] at (2,-0.85) {#1};
\end{tikzpicture}%
}

\newcommand\carc[1]{\mathcal{#1}}
\newcommand\cate[1]{\mathcal{#1}}

\newcommand\ile[1][n]{I^{\leftarrow}_{#1}}
\newcommand\iri[1][n]{I^{\rightarrow}_{#1}}
\newcommand\ido[1][n]{I^{\downarrow}_{#1}}
\newcommand\iup[1][n]{I^{\uparrow}_{#1}}

\newcommand\tvermatrix[7][]{%
\begin{tikzpicture}[#1]
\matrix[mimat,inner sep=0pt] (#7)
{
#2 \& #3 \\
#4 \& #5 \\
};
\draw (#7-1-1.north west) -- (#7-2-1.south west);
\draw (#7-1-1.north east) -- (#7-2-1.south east);
\draw (#7-1-2.north east) -- (#7-2-2.south east);
\draw (#7-1-1.north west) -- (#7-1-2.north east);
\draw[dashed] (#7-1-1.south west) -- (#7-1-2.south east);
\draw (#7-2-1.south west) -- (#7-2-2.south east);

\node[anchor=north,font=\footnotesize] at ([yshift=-0.5ex]#7.south) {$n\geq #6$};
\end{tikzpicture}%
}

\newcommand\ttmatrix[5][]{%
\begin{tikzpicture}[#1]
\matrix[mimat,inner sep=0pt] (mim)
{
#2 \& #3 \\
#4 \& #5 \\
};
\draw (mim-1-1.north west) -- (mim-2-1.south west);
\draw (mim-1-1.north east) -- (mim-2-1.south east);
\draw (mim-1-2.north east) -- (mim-2-2.south east);
\draw (mim-1-1.north west) -- (mim-1-2.north east);
\draw[dashed] (mim-1-1.south west) -- (mim-1-2.south east);
\draw (mim-2-1.south west) -- (mim-2-2.south east);
\end{tikzpicture}%
}

\DeclareMathOperator{\Ker}{Ker}
\DeclareMathOperator{\Coker}{Coker}
\DeclareMathOperator{\Ima}{Im}
\DeclareMathOperator{\Ind}{Ind}
\DeclareMathOperator{\Dim}{\underline{\dim}}

\DeclareMathOperator{\Rep}{rep}
\DeclareMathOperator{\Lrel}{lrel}
\DeclareMathOperator{\Hom}{Hom}
\DeclareMathOperator{\End}{End}
\DeclareMathOperator{\Ext}{Ext}
\DeclareMathOperator{\rad}{rad}
\DeclareMathOperator{\soc}{soc}

\newcommand\lreltt{\Lrel^{2}_{2}(k)}

\newcommand\repSk{\Rep(\mathcal{S},k)}

\newcommand\knob[1]{$k$\nobreakdash-\hspace{0pt}#1}

\newcommand\textdef[1]{\emph{#1}}

\title{Pairs of linear relations: exact structure, indecomposables and Auslander--Reiten theory}
\author{\href{mailto:sgallegohu@unal.edu.co}{Santiago Gallego Hurtado} \and \href{mailto:gmedinaar@unal.edu.co}{Gonzalo Medina}}
\date{\today}

\begin{document}

\maketitle

\begin{abstract}
We study the category of pairs of finite-dimensional linear relations
over an arbitrary field. We establish its main categorical properties
and construct a full and faithful additive functor from this category
into the category of finite-dimensional representations of a Euclidean
quiver of type $\widetilde{A}_{3}$. We describe the essential
image of this functor explicitly and show that it is closed under
subrepresentations and extensions. This allows us to endow the category
of pairs of linear relations with a natural exact structure in the sense
of Quillen. As an application, we obtain an explicit classification of
the indecomposable objects in terms of seven types of
matrix presentations, derived from the known classification of the
indecomposable representations of the quiver. Finally, we prove that the
resulting exact category has almost split sequences, and that its
Auslander--Reiten quiver is obtained from that of the quiver by deleting
exactly two vertices corresponding to the two simple representations at the
sources.
\end{abstract}


\section{Introduction}
\label{sec:introduction}
Linear relations provide a natural generalization of linear maps. They were introduced by MacLane in~~\cite{Mac1961} under the name additive relations and were subsequently studied by Towber in~\cite{Tow1971}. A linear relation from $V_{1}$ to
$V_{2}$ is a subspace of $V_{1}\oplus V_{2}$. Unlike a linear map, it may
relate a vector to several vectors or to none.

In this paper we study the category $\lreltt$ of pairs
of finite-dimensional linear relations over a field $k$. Its objects
are quadruples $(V_{1},V_{2},R_{1},R_{2})$, where $R_{1}$ and $R_{2}$ are subspaces of $V_{1}\oplus V_{2}$, and its morphisms are pairs of linear maps preserving both relations. In~\cite{DorMed2026}, this category was 
embedded into the category of representations of the four
subspace quiver and its indecomposable objects were classified. Here
we use instead the quiver $\carc{S}$ with two sources, two sinks and one
arrow from each source to each sink, whose underlying graph is the
Euclidean diagram $\widetilde{A}_{3}$. Representations of this quiver were studied initially by Nazarova in her classical work~\cite{Naz1967} and a more recent description can be found in~\cite{DorMed2025}. This yields a simpler
description of the essential image and allows us to develop the
Auslander--Reiten theory of $\lreltt$.

In Section~2 we show that $\lreltt$ is a Krull--Schmidt
category which is not abelian, but has kernels, images and cokernels,
enough projective and enough injective objects, and a duality.

In Section~\ref{sec:functors} we restrict the canonical projections of
$V_{1}\oplus V_{2}$ to $R_{1}$ and $R_{2}$ to obtain a full and faithful
additive functor $\func{G}\colon\lreltt\to\repSk$.
A representation lies in its essential image if and only if the two
maps from the source spaces to the direct sum of the sink spaces are
injective (Proposition~\ref{pro:characterization}). Hence the essential image is a
torsion-free class: it is closed under subrepresentations and
extensions, but not under quotients. Consequently
$\lreltt$ inherits an exact structure in the sense of
Quillen~\cite{Qui1973,Buh2010}, whose conflations we describe in
terms of the relations (Corollary~\ref{cor:exact}). The functor $\func{G}$ preserves
kernels but not cokernels.

In Section~\ref{sec:classification} we show that an indecomposable representation of $\carc{S}$
lies in the essential image of $\func{G}$ if and only if it is not
isomorphic to one of the simple representations at the sources.
From the classification of the indecomposable representations of
$\carc{S}$~\cite{DlaRin1976,DorMed2025} we recover, up to the natural symmetries, the
seven types of matrix presentations of indecomposable pairs of linear
relations obtained in~\cite{DorMed2026}.

In Section~\ref{sec:AR}, following the theory of almost split
sequences~\cite{AusRei1975,AusReiSma1995} and its extension to
subcategories~\cite{AusSma1981}, we prove that $\lreltt$ has
almost split sequences and that $\func{G}$ sends them to almost split
sequences of $\repSk$. The Auslander--Reiten quiver of
$\lreltt$ is obtained from that of $\repSk$
by deleting the vertices of the two excluded simple representations:
the postprojective and regular components are unchanged, and the
preinjective component loses two vertices. We also determine the
indecomposable Ext-projective and Ext-injective objects. There are
four of each, and only two of each are projective or injective in the
usual sense.

\section{Linear relations and their properties}
\label{sec:defpro}
\begin{defi}
Given a field $k$ and two vector spaces $V_{1}$ and $V_{2}$ over $k$, a \textdef{\knob{linear} relation}, or simply a \textdef{linear relation}, \textdef{from $V_{1}$ to $V_{2}$} is a triple $\rho=(V_{1},V_{2},R)$, where $R$ is a non-empty binary relation from $V_{1}$ to $V_{2}$ satisfying the following two conditions, throughout, as usual when working with binary relations, we write $vRw$ to indicate that $(v,w)\in R$:
\begin{enumerate}
\item $xRy$ implies $(ax)R(ay)$, for all $x\in V_{1}$, $y\in V_{2}$ and $a\in k$.
\item $xRy$ and $x'Ry'$ imply $(x+x')R(y+y')$, for all $x,x'\in V_{1}$ and $y,y'\in V_{2}$.
\end{enumerate}
\end{defi}
From the previous definition, we immediately obtain the following equivalent characterization of linear relations:
\begin{prop}
Let $V_{1}$ and $V_{2}$ be two vector spaces over $k$. Then $\rho=(V_{1},V_{2},R)$ is a linear relation from $V_{1}$ to $V_{2}$ if and only if $R$ is a \knob{subspace} of $V_{1}\oplus V_{2}$.\hfill\qedsymbol
\end{prop}
If $V_{1}$ and $V_{2}$ are finite dimensional over $k$, we say that the linear relation $\rho$ is \textdef{finite dimensional}.

We now present some examples of linear relations.
\begin{ejem}
Let $V_{1}$ and $V_{2}$ be vector spaces over $k$.
\begin{enumerate}
\item $(V_{1},V_{2},0\oplus 0)$ and $(V_{1},V_{2},V_{1}\oplus V_{2})$ are linear relations from $V_{1}$ to $V_{2}$.

\item\label{eje:asociadaoplineal} If $f\colon V_{1}\to V_{2}$ is a linear transformation from $V_{1}$ to $V_{2}$, let us define $R$ as the graph of $f$:
\[
R=\{ (x,f(x)) \mid x\in V_{1}\}.
\]
By definition, $R$ is a relation from $V_{1}$ to $V_{2}$. Since $f$ is a linear transformation, $f(0)=0$ and thus $0R0$ and $R\neq\emptyset$. If now $x,x'\in V_{1}$ and $a\in k$ are arbitrary, the linearity of $f$ implies that $(ax)R(af(x))$ and $(x+x')R(f(x)+f(x'))$, so the triple $\rho=(V_{1},V_{2},R)$ is a linear relation.
\end{enumerate}
\end{ejem}
Item~\ref{eje:asociadaoplineal} of the previous example shows that every linear transformation gives rise to a linear relation. In this case, we say that the relation is \textdef{associated to the transformation $f$}. However, not every linear relation comes from a linear transformation, as $(k,k,0\oplus k)$ shows. In this sense, linear relations are a generalization of linear transformations.

\begin{defi}
\label{def:morphismlrel}
A \textdef{morphism} $f\colon\rho\to\sigma$ from the linear relation $\rho=(V_{1},V_{2},R)$ to the linear relation $\sigma=(W_{1},W_{2},S)$ is a pair of linear transformations $f=(f_{1},f_{2})$, with $f_{1}\colon V_{1}\to W_{1}$ and $f_{2}\colon V_{2}\to W_{2}$, such that $xRy$ implies $f_{1}(x)Sf_{2}(y)$. A morphism $f=(f_{1},f_{2})\colon\rho\to\sigma$ is an \textdef{isomorphism} if both $f_{1}$ and $f_{2}$ are \knob{linear} isomorphisms such that $xRy$ if and only if $f_{1}(x)Sf_{2}(y)$. In this case, we write $\rho\simeq\sigma$.
\end{defi}
We next give the definitions of the operations with linear relations that will be useful later on.
\begin{defi}
\label{def:initialoperations}
The \textdef{inverse relation} of a \knob{linear} relation $\rho=(V_{1},V_{2},R)$ is given by $\rho^{-1}=(V_{2},V_{1},R^{-1})$, where $R^{-1}$ is the inverse relation of $R$ given by:
\[
(x,y)\in R^{-1} \text{ if and only if } (y,x)\in R.
\]
Given two \knob{linear} relations $\rho=(V_{1},V_{2},R)$ and $\sigma=(V_{2},V_{3},S)$, their \textdef{product} (or \textdef{composition}) is $\sigma\rho=(V_{1},V_{3},SR)$, where $SR$ is given by
\[
SR=\{(x,z)\in V_{1}\oplus V_{3} \mid (\exists y\in V_{2})(xRy \land ySz ) \}.
\]
The \textdef{dual relation} of a \knob{linear} relation $\rho=(V_{1},V_{2},R)$ is $\rho^{\ast}=(V_{2}^{\ast},V_{1}^{\ast},R^{\ast})$, where $V_{1}^{\ast}=\Hom_{k}(V_{1},k)$ and $V_{2}^{\ast}=\Hom_{k}(V_{2},k)$ are the algebraic duals of $V_{1}$ and $V_{2}$, respectively, and $R^{\ast}\subseteq V_{2}^{\ast}\oplus V_{1}^{\ast}$ is defined as follows:
\[
R^{\ast}=\{(f,g)\in V_{2}^{\ast}\oplus V_{1}^{\ast} \mid xRy \Rightarrow f(y)=g(x)\}.
\]
Given the linear relations $\rho=(V_{1},V_{2},R)$ and $\sigma=(W_{1},W_{2},S)$, we define their \textdef{direct sum} as $\rho\oplus\sigma=(V_{1}\oplus W_{1},V_{2}\oplus W_{2},R\oplus S)$.
\end{defi}

In the following proposition we present some of the main properties of the operations we have just defined.
\begin{prop}
\label{pro:operations}
Let $\rho$, $\sigma$, $\upsilon$ and $\chi$ be linear relations. Whenever products appear, we assume that the vector spaces on which the corresponding linear relations are defined are compatible with the formation of such products.
\begin{enumerate}
\item\label{ite:sonlineales} $\rho^{-1}$, $\rho^{\ast}$, $\sigma\rho$ and $\rho\oplus\sigma$ are linear relations.

\item\label{ite:dobledual} $(\rho^{-1})^{-1}=\rho$. If $\rho$ is a finite dimensional linear relation, then $(\rho^{\ast})^{\ast}\simeq\rho$.

\item\label{ite:asocia} $\upsilon(\sigma\rho)=(\upsilon\sigma)\rho$.

\item\label{ite:dualproducto} $(\sigma\rho)^{-1}=\rho^{-1}\sigma^{-1}$ and $(\sigma\rho)^{\ast}\simeq\rho^{\ast}\sigma^{\ast}$.

\item\label{ite:dualsuma} $(\rho\oplus\sigma)^{-1}=\rho^{-1}\oplus\sigma^{-1}$ \ \ and\ \ $(\rho\oplus\sigma)^{\ast}\simeq\rho^{\ast}\oplus\sigma^{\ast}$.

\item\label{ite:productosuma} $(\upsilon\oplus\chi)(\rho\oplus\sigma)=\upsilon\rho\oplus\chi\sigma$.
\end{enumerate}
\end{prop}
\begin{proof}
These properties are well known. See, for example,~\cite{Mac1961,Tow1971}.
\end{proof}

\subsection{The category of pairs of linear relations}

 Throughout, all vector spaces are assumed to be finite-dimensional.
 \begin{defi}
We will consider the category \textdef{$\lreltt$ of pairs of \knob{linear} relations}, whose objects have the form $\rho=(V_{1},V_{2},R_{1},R_{2})$, where  $V_{1}$, $V_{2}$ are \knob{vector} spaces and $R_{1}$, $R_{2}$ are \knob{linear} relations from $V_{1}$ to $V_{2}$. A morphism
\[
f\colon\rho=(V_{1},V_{2},R_{1},R_{2})\to\sigma=(W_{1},W_{2},S_{1},S_{2})
\]
is given by a pair of linear transformations $f=(f_{1},f_{2})$, with $f_{i}\colon V_{i}\to W_{i}$, for $i\in\{1,2\}$, such that
\[
xR_{i}y
\qquad\text{implies}\qquad
f_{1}(x)S_{i}f_{2}(y),
\]
for all $x\in V_{1}$, $y\in V_{2}$ and $i\in\{1,2\}$. Equivalently,
$(f_{1}\oplus f_{2})(R_{i})\subseteq S_{i}$ for $i\in\{1,2\}$. Composition and
identities are those of pairs of linear maps.

An object $\rho$ of $\lreltt$ is \textdef{indecomposable} if $\rho$ is non-zero and $\rho\simeq\sigma\oplus\tau$ implies $\sigma=0$ or $\tau=0$.
\end{defi}

In the notation $\lreltt$, the superscript indicates the number of relations and the subscript, the number of vector spaces.

Given an object $\rho=(V_{1},V_{2},R_{1},R_{2})$ of $\lreltt$, we can construct a \textdef{matrix presentation} of $\rho$ by fixing ordered bases $B$ and $C$ of $V_{1}$ and $V_{2}$, respectively, and forming, for each $i\in\{1,2\}$, the matrix
$M_{R_{i}}$ whose columns are the coordinates of the vectors of a basis of $R_{i}$, viewed as a subspace of $V_{1}\oplus V_{2}$, with respect to the ordered basis
\[
\{(u_j,0)\mid u_j\in B\}\cup\{(0,v_l)\mid v_l\in C\}
\]
of $V_{1}\oplus V_{2}$. Thus $\rho$ is presented by the pair of block matrices $M_{\rho}=\begin{array}{|c|c|} \hline M_{R_{1}} & M_{R_{2}} \\\hline\end{array}$, each with $\dim_{k} V_{1}+\dim_{k} V_{2}$ rows, divided into an upper block with $\dim_{k} V_{1}$ rows and a lower block with $\dim_{k} V_{2}$ rows:\par\vspace*{1\baselineskip}
\[
M_{\rho}=
\ttmatrix[remember picture,baseline=(current bounding box.center)]{\phantom{A}}{\phantom{A}}{\phantom{A}}{\phantom{A}}
\begin{tikzpicture}[remember picture,overlay]
\node[anchor=south] at (mim-1-1.north) {$M_{R_{1}}$};
\node[anchor=south] at (mim-1-2.north) {$M_{R_{2}}$};
\draw[decorate,decoration={brace,raise=2pt}]
  (mim-1-2.north east) --
    node[anchor=west,xshift=3pt] {$\dim_{k} V_{1}$}
  (mim-1-2.south east);
\draw[decorate,decoration={brace,raise=2pt}]
  (mim-2-2.north east) --
    node[anchor=west,xshift=3pt] {$\dim_{k} V_{2}$}
  (mim-2-2.south east);
\end{tikzpicture}
\]
\begin{ejem}
\label{ej:matrix}
Let $V_{1}=V_{2}=k^{2}$, with bases $B=\{u_{1},u_{2}\}$ and $C=\{v_{1},v_{2}\}$, and consider the object $\rho=(V_{1},V_{2},R_{1},R_{2})$, where $R_{1}=\{ (x,f(x)) \mid x\in V_{1}\}$ is the graph of a linear map $f\colon V_{1}\to V_{2}$ given by $f(u_{1})=v_{1}$, $f(u_{2})=v_{1}+v_{2}$, and $R_{2}$ is the subspace spanned by $(u_{1},v_{2})$ and $(0,v_{1})$. Taking the bases $\{(u_{1},f(u_{1})),(u_{2},f(u_{2}))\}$ of $R_{1}$ and $\{(u_{1},v_{2}),(0,v_{1})\}$ of $R_{2}$, we obtain
\[
M_{\rho}=
\ttmatrix[every node/.style={text width=2.5em},baseline=(current bounding box.center)]
  {\scriptsize\begin{matrix} 1 & 0 \\ 0 & 1\end{matrix}}
  {\scriptsize\begin{matrix} 1 & 0 \\ 0 & 0\end{matrix}}
  {\scriptsize\begin{matrix} 1 & 1 \\ 0 & 1\end{matrix}}
  {\scriptsize\begin{matrix} 0 & 1 \\ 1 & 0\end{matrix}}
\]
In general, the graph of a linear map $f$ is presented by
$\begingroup\renewcommand\arraystretch{1.2}
\begin{array}{|c|}\hline I_{n} \\ \hline [f]_{B,C} \\ \hline\end{array}\endgroup$,
where $n=\dim_{k} V_{1}$. Notice that $R_{2}$ is not the graph of a map, since
$0R_{2}\,v_{1}$ with $v_{1}\neq 0$.

If we change the bases of $V_{1}$, $V_{2}$, $R_{1}$ and $R_{2}$, the pair $M_{\rho}$ is replaced by
\[
\renewcommand\arraystretch{1.5}
\begin{array}{|c|c|}
\hline
\left[\begin{smallmatrix} P&0 \\ 0&Q\end{smallmatrix}\right] 
  M_{R_{1}}U_{1}
  &
  \left[\begin{smallmatrix} P&0\\ 0&Q\end{smallmatrix}\right]
  M_{R_{2}}U_{2} \\
\hline
\end{array}
\]
where $P$, $Q$, $U_{1}$ and $U_{2}$ are invertible matrices of the appropriate sizes. In particular, two objects of $\lreltt$ are isomorphic if and only if their matrix presentations can be obtained from each other by elementary column transformations performed independently in each matrix, and elementary row transformations performed within each horizontal block, simultaneously in both matrices.
\end{ejem}

\begin{teor}
\label{teo:KS}
The category $\lreltt$ is a Krull--Schmidt category.
\end{teor}

\begin{proof}
We first prove that $\lreltt$ is additive. Let $\rho=(V_{1},V_{2},R_{1},R_{2})$ and
$\sigma=(W_{1},W_{2},S_{1},S_{2})$ be objects of $\lreltt$. If
$f=(f_{1},f_{2})$ and $g=(g_{1},g_{2})$ are morphisms from $\rho$ to $\sigma$ and
$\lambda\in k$, then for every $(x,y)\in R_{i}$ we have
\[
\big((\lambda f_{1} + g_{1})(x),(\lambda f_{2} + g_{2})(y)\big)
= \lambda(f_{1}(x),f_{2}(y)) + (g_{1}(x),g_{2}(y))\in S_{i},
\]
since $S_{i}$ is a subspace. Hence $\Hom(\rho,\sigma)$ is a $k$-vector space, a
subspace of the space of pairs of linear maps $(V_{1}\to W_{1},V_{2}\to W_{2})$, and composition, being computed componentwise, is $k$-bilinear. The object
$0=(0,0,0,0)$ is a zero object. Finally, the biproduct of $\rho$ and $\sigma$
is
\[
\rho\oplus\sigma=(V_{1}\oplus W_{1},V_{2}\oplus W_{2},R_{1}\oplus S_{1},R_{2}\oplus S_{2}),
\]
where $R_{i}\oplus S_{i}$ denotes the subspace 
$\{((x,x'),(y,y'))\mid (x,y)\in R_{i},(x',y')\in S_{i}\}$ of
$(V_{1}\oplus W_{1})\oplus(V_{2}\oplus W_{2})$. Indeed, the canonical injections
$\iota_{\rho}=(\iota_{V_{1}},\iota_{V_{2}})$, $\iota_{\sigma}=(\iota_{W_{1}},\iota_{W_{2}})$ and projections $\pi_{\rho}=(\pi_{V_{1}},\pi_{V_{2}})$ and $\pi_{\sigma}=(\pi_{W_{1}},\pi_{W_{2}})$ are clearly morphisms in $\lreltt$, and they satisfy
\[
\pi_{\rho}\iota_{\rho}=1_{\rho},
\qquad 
\pi_{\sigma}\iota_{\sigma}=1_{\sigma},
\quad\text{and}\quad
\iota_{\rho}\pi_{\rho} + \iota_{\sigma}\pi_{\sigma} =1 _{\rho\oplus\sigma},
\] 
because these
identities hold componentwise. Thus $\lreltt$ is a $k$-linear additive
category.

It remains to prove the Krull--Schmidt property. Each space
$\Hom(\rho,\sigma)$ is finite-dimensional, being a subspace of
$\Hom_{k}(V_{1},W_{1})\times\Hom_{k}(V_{2},W_{2})$. In particular,
$\End(\rho)$ is a finite-dimensional $k$-algebra. Hence it suffices
to show that idempotents split. Let $e=(e_{1},e_{2})$ be an idempotent endomorphism of $\rho$ and put $E=e_{1}\oplus e_{2}$, an idempotent endomorphism of $V_{1}\oplus V_{2}$ with $E(R_{i})\subseteq R_{i}$. Every $z\in R_{i}$ can be written as $z=Ez+(1-E)z$ with both summands in $R_{i}$, so $R_{i}=E(R_{i})\oplus(1-E)(R_{i})$. Consequently
\[
\rho\simeq
\bigl( \Ima e_{1},\Ima e_{2},E(R_{1}),E(R_{2}) \bigr)
\oplus
\bigl( \Ker e_{1},\Ker e_{2},(1-E)(R_{1}),(1-E)(R_{2}) \bigr),
\]
and $e$ is the composition of the projection onto the first summand followed by
the inclusion. An additive category in which idempotents split and all
endomorphism rings are finite-dimensional algebras is a Krull--Schmidt category
(see, for example, \cite[Corollary 4.4]{Kra2015}).
\end{proof}

\begin{prop}
\label{pro:epimono}
Let $f\colon\rho=(V_{1},V_{2},R_{1},R_{2})\to\sigma=(W_{1},W_{2},S_{1},S_{2})$ be a morphism in $\lreltt$. Then
\begin{enumerate}
\item\label{ite:mono} $f$ is a monomorphism if and only if $f_{1}$ and $f_{2}$ are injective.

\item\label{ite:epi} $f$ is an epimorphism if and only if $f_{1}$ and $f_{2}$ are surjective.
\end{enumerate}
\end{prop}
\begin{proof}
\ref{ite:mono} Suppose first that $f_{1}$ and $f_{2}$ are injective. If
$g,h\colon\upsilon\to\rho$ are morphisms in $\lreltt$ such that $fg=fh$, then
$f_{i}g_{i}=f_{i}h_{i}$, and the injectivity of $f_{i}$ gives $g_{i}=h_{i}$ for
$i\in\{1,2\}$, hence $g=h$. Conversely, suppose that $f$ is a monomorphism and
let $x\in\Ker f_{1}$. Consider the object $\upsilon=(k,0,0,0)$ and the pairs
$g=(g_{1},0)$ and $h=(0,0)$ from $\upsilon$ to $\rho$, where $g_{1}\colon k\to V_{1}$ is given by $1\mapsto x$. Both are morphisms, since the relations of $\upsilon$ are trivial. Moreover $fg=(f_{1}g_{1},0)=0=fh$, because $f_{1}(x)=0$. Since $f$ is a monomorphism, $g=h$, that is, $x=g_{1}(1)=0$. Hence $f_{1}$ is injective. Analogously, using the object $(0,k,0,0)$, we see that $f_{2}$ is injective.

\ref{ite:epi} Suppose first that $f_{1}$ and $f_{2}$ are surjective. If
$g,h\colon\sigma\to\upsilon$ are morphisms in $\lreltt$ such that $gf=hf$,
then $g_{i}f_{i}=h_{i}f_{i}$ for $i\in\{1,2\}$. Since $f_{i}$ is surjective, every
$w\in W_{i}$ has the form $w=f_{i}(v)$, and so $g_{i}(w)=g_{i}f_{i}(v)=h_{i}f_{i}(v)=h_{i}(w)$. Thus $g_{i}=h_{i}$ for $i\in\{1,2\}$, which implies $g=h$. Conversely, suppose that $f$ is an epimorphism. Let us see, for instance, that $f_{1}$ is
surjective. To this end, let $X=W_{1}/\Ima f_{1}$ and let $q\colon W_{1}\to X$ be
the canonical projection. If we define
$\upsilon=(X,W_{2},X\oplus W_{2},X\oplus W_{2})$, then $\hat q=(q,\id{W_{2}})$ and
$\hat 0=(0,\id{W_{2}})$ are morphisms from $\sigma$ to $\upsilon$, since any pair of
images of elements related by $S_{1}$ or $S_{2}$ lies in $X\oplus W_{2}$, the full
linear relation between $X$ and $W_{2}$. Moreover, since $qf_{1}=0$, we have
$\hat q f=\hat 0 f$, which implies, $f$ being an epimorphism, that $\hat q=\hat 0$. In particular $q=0$, that is, $\Ima f_{1}=W_{1}$. Hence $f_{1}$ is surjective. Analogously, $f_{2}$ is surjective.
\end{proof}

\begin{nota}
\label{not:nonabelian}
The category $\lreltt$ is not abelian. Indeed, consider the morphism
\[
\iota=(\id{k},\id{k})\colon (k,k,0,0)\longrightarrow (k,k,k\oplus k,k\oplus k)
\]
in $\lreltt$. By Proposition~\ref{pro:epimono}, $\iota$ is both a
monomorphism and an epimorphism. However, $\iota$ is not an isomorphism: its
only possible inverse is $(\id{k},\id{k})$, which is not a morphism from
$(k,k,k\oplus k,k\oplus k)$ to $(k,k,0,0)$, since $(1,1)\in k\oplus k$ but
$(1,1)\notin 0$. Since in an abelian category every morphism which is both a
monomorphism and an epimorphism is an isomorphism, $\lreltt$ is not
abelian.
\end{nota}

Although $\lreltt$ is not abelian, the following result shows that it
does have kernels, images and cokernels. Recall (see \cite{Mac1998}) that
an \emph{image} of a morphism $f\colon\rho\to\sigma$ is a monomorphism
$m\colon\Ima f\to\sigma$ through which $f$ factors, say $f=me$, and which is
universal with this property: for every factorization $f=m'e'$ with $m'$ a
monomorphism there exists a (necessarily unique) morphism $t$ such that
$m=m't$.

\begin{prop}
\label{pro:kernels}
Let $f\colon\rho=(V_{1},V_{2},R_{1},R_{2})\to\sigma=(W_{1},W_{2},S_{1},S_{2})$ be a morphism in
$\lreltt$. Then $f$ admits a kernel, an image and a cokernel.
\end{prop}
\begin{proof}
\emph{Kernel.} Let us define
\[
\Ker f=\big(\Ker f_{1},\Ker f_{2},\,(\Ker f_{1}\oplus\Ker f_{2})\cap R_{1},\,(\Ker f_{1}\oplus\Ker f_{2})\cap R_{2}\big).
\]
We claim that the pair $(\Ker f,\iota)$, where
$\iota=(\iota_{1}\colon\Ker f_{1}\to V_{1},\ \iota_{2}\colon\Ker f_{2}\to V_{2})$ are the
canonical inclusions, is a kernel for $f$.

Indeed, it is clear that $\iota\colon\Ker f\to\rho$ is a morphism. Notice that
$f\iota=(f_{1}\iota_{1},f_{2}\iota_{2})=(0,0)=0$. Suppose that
$j\colon\upsilon=(U_{1},U_{2},T_{1},T_{2})\to\rho$ is a morphism such that $fj=0$. Notice
that the diagram
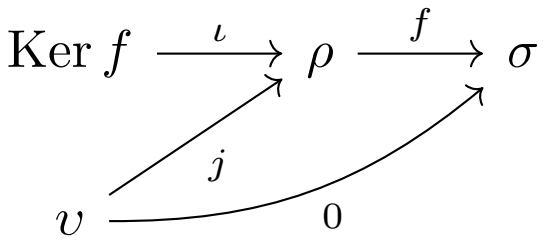
\[
\begin{tikzcd}
\Ker f \arrow[r,"\iota"] & \rho \arrow[r,"f"] & \sigma\\
\upsilon \arrow[ur,"j"'] \arrow[urr,bend right=20,"0"'] & &
\end{tikzcd}
\]
induces, for each $i\in\{1,2\}$, a diagram of linear maps
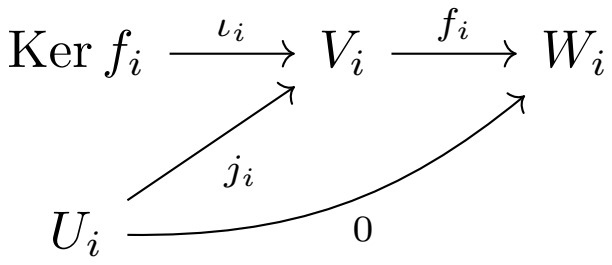
\[
\begin{tikzcd}
\Ker f_{i} \arrow[r,"\iota_{i}"] & V_{i} \arrow[r,"f_{i}"] & W_{i}\\
U_{i} \arrow[ur,"j_{i}"'] \arrow[urr,bend right=20,"0"'] & &
\end{tikzcd}
\]
Since $f_{i}j_{i}=0$, we have $\Ima(j_{i})\subseteq\Ker f_{i}$. This means that the
corestriction $h_{i}\colon U_{i}\to\Ker f_{i}$ of $j_{i}$ is well defined. It makes
the previous diagram commute, that is, $\iota_{i}h_{i}=j_{i}$, and it is unique with
this property, because $\iota_{i}$ is injective. Now consider the pair
$h=(h_{1},h_{2})\colon\upsilon\to\Ker f$. It is a morphism in $\lreltt$: if
$(u,u')\in T_{i}$, then $(j_{1}(u),j_{2}(u'))\in R_{i}$, because $j$ is a morphism,
and $(j_{1}(u),j_{2}(u'))\in\Ker f_{1}\oplus\Ker f_{2}$, hence
$(h_{1}(u),h_{2}(u'))\in(\Ker f_{1}\oplus\Ker f_{2})\cap R_{i}$. Clearly $\iota h=j$,
and since the $h_{i}$ are unique, $h$ is unique with this property. This shows
that $(\Ker f,\iota)$ is a kernel for $f$.

\emph{Cokernel.} Let us now consider the object
\[
\Coker f=\big(\Coker f_{1},\Coker f_{2},\,(\pi_{1}\oplus\pi_{2})(S_{1}),\,(\pi_{1}\oplus\pi_{2})(S_{2})\big)
\]
in $\lreltt$, where $\Coker f_{i}=W_{i}/\Ima f_{i}$. The pair $(\Coker f,\pi)$,
where $\pi=(\pi_{1},\pi_{2})$ are the canonical projections, is a cokernel for $f$.

It is immediate that $\pi\colon\sigma\to\Coker f$ is a morphism, and moreover
$\pi f=0$. Suppose that there exists another morphism
$p\colon\sigma\to\omega=(X_{1},X_{2},T_{1},T_{2})$ such that $pf=0$. The resulting
diagram
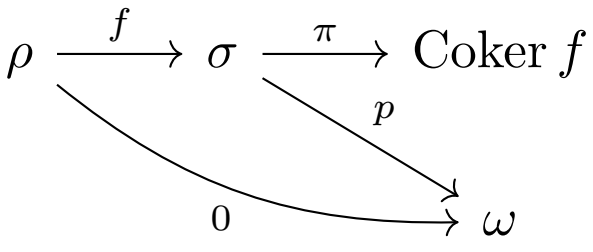
\[
\begin{tikzcd}
\rho \arrow[r,"f"] \arrow[drr,bend right=20,"0"'] & \sigma \arrow[r,"\pi"] \arrow[dr,"p"] & \Coker f\\
& & \omega
\end{tikzcd}
\]
induces, for each $i\in\{1,2\}$, a diagram of linear maps
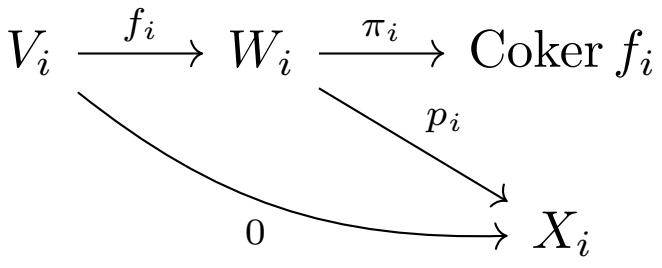
\[
\begin{tikzcd}
V_{i} \arrow[r,"f_{i}"] \arrow[drr,bend right=20,"0"'] & W_{i} \arrow[r,"\pi_{i}"] \arrow[dr,"p_{i}"] & \Coker f_{i}\\
& & X_{i}
\end{tikzcd}
\]
Since $pf=0$, we have $\Ima f_{i}\subseteq\Ker p_{i}$. Therefore the assignment
$\phi_{i}\colon W_{i}/\Ima f_{i}\to X_{i}$ given by $\phi_{i}(x+\Ima f_{i})=p_{i}(x)$ is well
defined. It clearly makes the previous diagram commute, and it is the only map
with this property, because $\pi_{i}$ is surjective. Now, the pair
$\phi=(\phi_{1},\phi_{2})\colon\Coker f\to\omega$ is a morphism: if
$(x,y)\in(\pi_{1}\oplus\pi_{2})(S_{i})$, then $(x,y)=(\pi_{1}(a),\pi_{2}(b))$ for some
pair $(a,b)\in S_{i}$. Since $p$ is a morphism, we have $p_{1}(a)\,T_{i}\,p_{2}(b)$.
But notice that
\begin{gather*}
p_{1}(a)=\phi_{1}(a+\Ima f_{1})=\phi_{1}(\pi_{1}(a))=\phi_{1}(x) \\
\shortintertext{and}
p_{2}(b)=\phi_{2}(b+\Ima f_{2})=\phi_{2}(\pi_{2}(b))=\phi_{2}(y),
\end{gather*}
which implies $\phi_{1}(x)\,T_{i}\,\phi_{2}(y)$. Now, it is clear that $\phi\pi=p$,
and $\phi$ is unique by virtue of the uniqueness of each $\phi_{i}$. This proves
that the pair $(\Coker f,\pi)$ is indeed a cokernel for $f$.

\emph{Image.} Let us define
\[
\Ima f=\big(\Ima f_{1},\Ima f_{2},\,(f_{1}\oplus f_{2})(R_{1}),\,(f_{1}\oplus f_{2})(R_{2})\big),
\]
and let $m=(m_{1},m_{2})\colon\Ima f\to\sigma$ be the pair of canonical inclusions
and $e=(e_{1},e_{2})\colon\rho\to\Ima f$ the pair of corestrictions of $f_{1}$ and
$f_{2}$. Since $(f_{1}\oplus f_{2})(R_{i})\subseteq S_{i}$, the pair $m$ is a morphism, and it is a monomorphism by Proposition~\ref{pro:epimono}. By construction,
$e$ is a morphism and $f=me$. We claim that $(\Ima f,m)$ is an image for $f$.

Indeed, suppose that $f=m'e'$, where $e'\colon\rho\to\upsilon=(U_{1},U_{2},T_{1},T_{2})$
and $m'\colon\upsilon\to\sigma$ is a monomorphism. By
Proposition~\ref{pro:epimono}, $m'_{1}$ and $m'_{2}$ are injective. For each
$i\in\{1,2\}$, the assignment $t_{i}\colon\Ima f_{i}\to U_{i}$ given by
$t_{i}(f_{i}(x))=e'_{i}(x)$ is well defined: if $f_{i}(x)=f_{i}(x')$, then
$m'_{i}e'_{i}(x)=m'_{i}e'_{i}(x')$, and hence $e'_{i}(x)=e'_{i}(x')$. Clearly $t_{i}$ is
linear and $m'_{i}t_{i}=m_{i}$. The pair $t=(t_{1},t_{2})\colon\Ima f\to\upsilon$ is a
morphism: an element of $(f_{1}\oplus f_{2})(R_{i})$ has the form
$(f_{1}(x),f_{2}(y))$ with $(x,y)\in R_{i}$, and
$(t_{1}f_{1}(x),t_{2}f_{2}(y))=(e'_{1}(x),e'_{2}(y))\in T_{i}$, since $e'$ is a morphism.
Thus $m=m't$, and $t$ is unique because $m'$ is a monomorphism. This shows
that $(\Ima f,m)$ is an image for $f$.
\end{proof}

\begin{nota}
\label{not:kernels}
The constructions in the proof of Proposition~\ref{pro:kernels} show how far $\lreltt$ is from being abelian.
\begin{enumerate}
\item\label{ite:notaker} A morphism $f\colon\rho\to\sigma$ is a kernel of some morphism if
and only if $f_{1}$ and $f_{2}$ are injective and
$R_{i}=(f_{1}\oplus f_{2})^{-1}(S_{i})$ for $i\in\{1,2\}$, that is, if $\rho$ carries
the relations induced by $\sigma$. Dually, $f$ is a cokernel if and only if
$f_{1}$ and $f_{2}$ are surjective and $S_{i}=(f_{1}\oplus f_{2})(R_{i})$ for
$i\in\{1,2\}$. In particular, the monomorphism and epimorphism $\iota$ of
Remark~\ref{not:nonabelian} is neither a kernel nor a cokernel.

\item\label{ite:notacoker} One checks directly that $\Coker(\Ker f)\cong\Ima f$, while
\[
\Ker(\Coker f)=\big(\Ima f_{1},\Ima f_{2},\,S_{1}\cap(\Ima f_{1}\oplus\Ima f_{2}),\,S_{2}\cap(\Ima f_{1}\oplus\Ima f_{2})\big).
\]
The canonical morphism $\Coker(\Ker f)\to\Ker(\Coker f)$ is the pair of
identities, which is an isomorphism if and only if
$(f_{1}\oplus f_{2})(R_{i})=S_{i}\cap(\Ima f_{1}\oplus\Ima f_{2})$ for $i\in\{1,2\}$. This
condition fails, for instance, for the morphism $\iota$ of
Remark~\ref{not:nonabelian}.
\end{enumerate}
Finally, \ref{ite:notaker} follows from \ref{ite:notacoker}. Notice that a monomorphism $f$ is isomorphic to
$\Ker(\Coker f)$ if and only if $(f_{1}\oplus f_{2})(R_{i})=S_{i}\cap\Ima(f_{1}\oplus f_{2})$,
which, $f_{1}\oplus f_{2}$ being injective, is equivalent to
$R_{i}=(f_{1}\oplus f_{2})^{-1}(S_{i})$. The statement for cokernels is dual.
\end{nota}

In abelian categories the study of projective, injective and simple objects is of great interest. In the next section we shall see that the category $\lreltt$ can be embedded in an abelian category. More precisely, we shall see that this category is equivalent to a full subcategory of the category of representations of a certain quiver. This fact motivates asking what certain kinds of objects should look like. Let us first consider the following results.

With the aim of classifying the projective objects in $\lreltt$, let us
consider an object of the form $\rho=(V_{1},V_{2},0,0)$ in $\lreltt$ and let
$\sigma=(W_{1},W_{2},S_{1},S_{2})$ be an arbitrary object. Any pair of $k$-linear maps $f_{i}\colon V_{i}\to W_{i}$ defines a morphism $f=(f_{1},f_{2})$ trivially, since the relations of $\rho$ are the trivial ones. This, together with the fact that every surjective linear map admits a linear section (it suffices to choose a preimage of each vector of a basis), suggests that $\rho$ is a projective object in $\lreltt$. In fact, we have the following result.
\begin{prop}
\label{pro:projectives}
An object $\rho=(V_{1},V_{2},R_{1},R_{2})$ of $\lreltt$ is projective if and only if $R_{1}=0$ and $R_{2}=0$.
\end{prop}
\begin{proof}
Suppose first that $\rho=(V_{1},V_{2},0,0)$. A diagram in $\lreltt$ of the form
\[
\begin{tikzcd}
& \rho \arrow[d,"f"]\\
(U_{1},U_{2},G_{1},G_{2}) \arrow[r,"g"] & (W_{1},W_{2},S_{1},S_{2})
\end{tikzcd}
\]
with $g$ an epimorphism induces, for each $i\in\{1,2\}$, a diagram of the form
\[
\begin{tikzcd}
& V_{i} \arrow[d,"f_{i}"]\\
U_{i} \arrow[r,"g_{i}"] & W_{i}
\end{tikzcd}
\]
By Proposition~\ref{pro:epimono}, $g_{i}$ is a surjective map, hence it admits
a linear section $s_{i}\colon W_{i}\to U_{i}$, that is, $g_{i}s_{i}=\id{W_{i}}$, and the
linear map $h_{i}=s_{i}f_{i}\colon V_{i}\to U_{i}$ satisfies $g_{i}h_{i}=f_{i}$. By the observation above, the pair $h=(h_{1},h_{2})$ is a morphism from $\rho$ to $(U_{1},U_{2},G_{1},G_{2})$, which makes the following diagram commute:
\[
\begin{tikzcd}
& \rho \arrow[d,"f"] \arrow[dl,"h"']\\
(U_{1},U_{2},G_{1},G_{2}) \arrow[r,"g"] & (W_{1},W_{2},S_{1},S_{2})
\end{tikzcd}
\]
Hence $\rho$ is projective.

Conversely, suppose that $\rho=(V_{1},V_{2},R_{1},R_{2})$ is a projective object and
consider the diagram
\[
\begin{tikzcd}
& \rho \arrow[d,"f"]\\
(V_{1},V_{2},0,0) \arrow[r,"g"] & (V_{1},V_{2},R_{1},R_{2})
\end{tikzcd}
\]
where $f=(\id{V_{1}},\id{V_{2}})=g$. Since $g$ is an epimorphism, we can find a
morphism $h=(h_{1},h_{2})\colon\rho\to(V_{1},V_{2},0,0)$ such that $gh=f$. This can
only happen if $h_{i}=\id{V_{i}}$ for $i\in\{1,2\}$. But since $h$ is a morphism,
if $(x,y)\in R_{i}$ then $(h_{1}(x),h_{2}(y))=(x,y)\in 0$. This implies that $R_{i}=0$
for $i\in\{1,2\}$.
\end{proof}

Let us now notice that, for an object of the form
$\rho=(V_{1},V_{2},V_{1}\oplus V_{2},V_{1}\oplus V_{2})$, any pair of $k$-linear maps $f_{i}\colon W_{i}\to V_{i}$. for $i\in\{1,2\}$, defines a morphism
$f\colon(W_{1},W_{2},S_{1},S_{2})\to\rho$, whatever the subspaces $S_{1},S_{2}$ of $W_{1}\oplus W_{2}$ are. This observation, together with the fact that every injective linear map admits a linear retraction, leads to the following
result.

\begin{prop}
\label{pro:injectives}
An object $\rho=(V_{1},V_{2},R_{1},R_{2})$ of $\lreltt$ is injective if and only
if $R_{1}=V_{1}\oplus V_{2}$ and $R_{2}=V_{1}\oplus V_{2}$.
\end{prop}
\begin{proof}
Suppose first that $\rho=(V_{1},V_{2},V_{1}\oplus V_{2},V_{1}\oplus V_{2})$, and let
$g\colon(U_{1},U_{2},G_{1},G_{2})\to(W_{1},W_{2},S_{1},S_{2})$ be a monomorphism and
$f\colon(U_{1},U_{2},G_{1},G_{2})\to\rho$ a morphism. By part \ref{ite:mono} of
Proposition~\ref{pro:epimono}, each $g_{i}$ is injective, hence it admits a
linear retraction $r_{i}\colon W_{i}\to U_{i}$, that is, $r_{i}g_{i}=\id{U_{i}}$, and the
linear map $h_{i}=f_{i}r_{i}\colon W_{i}\to V_{i}$ satisfies $h_{i}g_{i}=f_{i}$. By the
observation above, $h=(h_{1},h_{2})\colon(W_{1},W_{2},S_{1},S_{2})\to\rho$ is a morphism,
and $hg=f$. Hence $\rho$ is injective.

Conversely, consider an injective object $\rho=(V_{1},V_{2},R_{1},R_{2})$ in
$\lreltt$. If we take a pair $(x,y)\in V_{1}\oplus V_{2}$, we can define
$f_{1}\colon k\to V_{1}$ by means of the assignment $1\mapsto x$ and
$f_{2}\colon k\to V_{2}$ by means of $1\mapsto y$. These $k$-linear maps induce the
following diagram in $\lreltt$:
\[
\begin{tikzcd}
\rho & \\
(k,k,0,0) \arrow[u,"f"] \arrow[r,"\iota"'] & (k,k,k\oplus k,k\oplus k)
\end{tikzcd}
\]
where $\iota=(\id{k},\id{k})$ is a monomorphism. By the injectivity of $\rho$, we
can find a morphism $g\colon(k,k,k\oplus k,k\oplus k)\to\rho$ that makes the
following diagram commute:
\[
\begin{tikzcd}
\rho & \\
(k,k,0,0) \arrow[u,"f"] \arrow[r,"\iota"'] & (k,k,k\oplus k,k\oplus k) \arrow[ul,"g"']
\end{tikzcd}
\]
Since $\iota$ consists only of identities, we in fact have $f_{i}=g_{i}$ for
$i\in\{1,2\}$. Since $g$ is a morphism and $(1,1)$ belongs to both relations
$k\oplus k$, we have $g_{1}(1)\,R_{i}\,g_{2}(1)$, that is, $f_{1}(1)\,R_{i}\,f_{2}(1)$, for $i\in\{1,2\}$. In other words, $x\,R_{1}\,y$ and $x\,R_{2}\,y$. Since $(x,y)$ was
arbitrary, $R_{1}=V_{1}\oplus V_{2}=R_{2}$.
\end{proof}

\begin{teor}
\label{teo:enough}
The category $\lreltt$ has enough projective objects and enough injective
objects.
\end{teor}
\begin{proof}
Let $\rho=(V_{1},V_{2},R_{1},R_{2})$ be an object of $\lreltt$. The pair
$(\id{V_{1}},\id{V_{2}})$ defines a morphism
\[
(V_{1},V_{2},0,0)\longrightarrow\rho,
\]
which is an epimorphism by Proposition~\ref{pro:epimono}, and whose domain is
projective by Proposition~\ref{pro:projectives}. Analogously, the pair
$(\id{V_{1}},\id{V_{2}})$ defines a monomorphism
\[
\rho\longrightarrow(V_{1},V_{2},V_{1}\oplus V_{2},V_{1}\oplus V_{2}),
\]
whose codomain is injective by Proposition~\ref{pro:injectives}.
\end{proof}

\begin{defi}
The \emph{dual} of an object $\rho=(V_1,V_2,R_1,R_2)$ of
$\lreltt$ is $\rho^*=(V_{2}^{*},V_{1}^{*},R_{1}^{*},R_{2}^{*})$, where
$R_{i}^{*}$ is as in Definition~\ref{def:initialoperations}. If $f=(f_{1},f_{2})\colon\rho\to\sigma$ is a
morphism, we set $f^{*}=(f_{2}^{*},f_{1}^{*})\colon\sigma^{*}\to\rho^{*}$.
\end{defi}

\begin{prop}
\label{pro:dual}
The assignment $\rho\mapsto\rho^{*}$, $f\mapsto f^{*}$, defines a duality
\[
(-)^{*}\colon\lreltt^{\mathrm{op}}\to\lreltt.
\]
It preserves direct sums and interchanges the projective and the injective
objects of $\lreltt$.
\end{prop}
\begin{proof}
Let $\sigma=(W_{1},W_{2},S_{1},S_{2})$. If $(\varphi,\psi)\in S_{i}^{*}$ and
$xR_{i}y$, then $f_{1}(x)S_{i}\,f_{2}(y)$, so
$\varphi(f_{2}(y))=\psi(f_{1}(x))$, that is,
$(\varphi f_{2},\psi f_{1})\in R_{i}^{*}$, and $f^{*}$ is a morphism.
Functoriality is clear, and the natural isomorphisms
$V_{j}\simeq V_{j}^{**}$ give $\rho^{**}\simeq\rho$ by
Proposition~\ref{pro:operations}\ref{ite:dobledual}. Compatibility with direct sums follows from
Proposition~\ref{pro:operations}\ref{ite:dualsuma}. Finally, $0^{*}=V_{2}^{*}\oplus V_{1}^{*}$ and
$(V_{1}\oplus V_{2})^{*}=0$, so the last assertion follows from
Propositions~\ref{pro:projectives} and~\ref{pro:injectives}.
\end{proof}

\section{The main functor}
\label{sec:functors}
Let us first present the quiver that will play a central role in what follows.
We denote by $\carc{S}$ the quiver
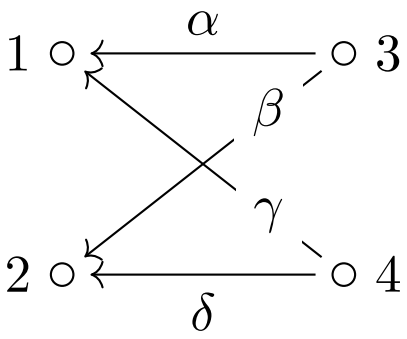
\[
\begin{tikzpicture}[node distance=1.3cm and 1.7cm]
\node[copo,label={left:$1$}] (1) {};
\node[copo,below=of 1,label={left:$2$}] (2) {};
\node[copo,right=of 1,label={right:$3$}] (3) {};
\node[copo,below=of 3,label={right:$4$}] (4) {};
\draw[corto,->]
  (3) --
     node[above] {$\alpha$}
  (1);
\draw[corto,->]
  (3) --
     node[fill=white,near start] {$\beta$}
  (2);
\draw[corto,->]
  (4) --
     node[fill=white,near start] {$\gamma$}
  (1);
\draw[corto,->]
  (4) --
     node[below] {$\delta$}
  (2);
\end{tikzpicture}
\]
with two sources, $3$ and $4$, two sinks, $1$ and $2$, and one arrow from each
source to each sink. Its underlying graph is a cycle with four vertices, that
is, a Euclidean graph of type $\widetilde{A}_{3}$. 

A finite-dimensional representation of $\carc{S}$ over $k$ is a tuple
\[
V=(V_{1},V_{2},V_{3},V_{4},
f_{\alpha},f_{\beta},f_{\gamma},f_{\delta}),
\] 
where the $V_{j}$ are finite-dimensional $k$-vector spaces and
\begin{align*}
f_{\alpha} \colon V_{3} &\to V_{1}, 
  & f_{\beta} \colon V_{3} &\to V_{2}, \\
f_{\gamma} \colon V_{4} &\to V_{1}, 
  & f_{\delta}\colon V_{4} &\to V_{2}
\end{align*} 
are linear maps. A morphism $\varphi\colon V\to W$ of representations 
\begin{gather*}
V=(V_{1},V_{2},V_{3},V_{4},
f_{\alpha},f_{\beta},f_{\gamma},f_{\delta}) \\
\shortintertext{and}
W=(W_{1},W_{2},W_{3},W_{4},
g_{\alpha},g_{\beta},g_{\gamma},g_{\delta}),\\
\end{gather*}
is a tuple
$\varphi=(\varphi_{1},\varphi_{2},\varphi_{3},\varphi_{4})$ of linear maps
$\varphi_{j}\colon V_{j}\to W_{j}$ such that
\[
\varphi_{1}f_{\alpha}=g_{\alpha}\varphi_{3},\quad
\varphi_{2}f_{\beta}=g_{\beta}\varphi_{3},\quad
\varphi_{1}f_{\gamma}=g_{\gamma}\varphi_{4},\quad
\varphi_{2}f_{\delta}=g_{\delta}\varphi_{4}.
\]
We denote by $\repSk$ the category so obtained. It is a $k$-linear abelian
category, in which kernels, cokernels and direct sums are computed vertexwise.
In particular, a morphism $\varphi$ is a monomorphism (respectively, an
epimorphism) if and only if every $\varphi_j$ is injective (respectively,
surjective).

For $j\in\{1,2,3,4\}$, we denote by $S(j)$, $P(j)$, and $I(j)$ the simple, the indecomposable projective, and the indecomposable injective object at vertex $j$, respectively. 

\begin{defi}
\label{def:G}
Let $\rho=(V_{1},V_{2},R_{1},R_{2})$ be an object of $\lreltt$. Let
$j_{i}\colon R_{i}\to V_{1}\oplus V_{2}$ be the inclusion maps and
$\pi_{i}\colon V_{1}\oplus V_{2}\to V_{i}$ the usual projections. We define
\[
\func{G}(\rho)=(V_{1},V_{2},R_{1},R_{2},\,\pi_{1}j_{1},\pi_{2}j_{1},\pi_{1}j_{2},\pi_{2}j_{2}),
\]
which is a representation of $\carc{S}$. If
$f\colon\rho\to\sigma=(W_{1},W_{2},S_{1},S_{2})$ is a morphism in $\lreltt$, we
define
\[
\func{G}(f)=\big(f_{1},\,f_{2},\,(f_{1}\oplus f_{2})|_{R_{1}},\,(f_{1}\oplus f_{2})|_{R_{2}}\big),
\]
where $(f_{1}\oplus f_{2})|_{R_{i}}\colon R_{i}\to S_{i}$ denotes the restriction of
$f_{1}\oplus f_{2}$ to $R_{i}$ (corestricted to $S_{i}$).
\end{defi}

Let us verify that $\func{G}(f)\colon\func{G}(\rho)\to\func{G}(\sigma)$ is well defined and is a
morphism of representations. Recall that $f$ being a morphism means that, for
each $i\in\{1,2\}$, $x\,R_{i}\,y$ implies $f_{1}(x)\,S_{i}\,f_{2}(y)$, that is,
$(f_{1}\oplus f_{2})(R_{i})\subseteq S_{i}$. In other words, the maps
$(f_{1}\oplus f_{2})|_{R_{i}}\colon R_{i}\to S_{i}$ are well defined. To prove that
$\func{G}(f)$ is a morphism of representations it suffices to prove that the squares
induced by the arrows $\alpha$ and $\beta$ commute, since for the remaining
arrows of $\carc{S}$ the proof is analogous. Let us see, for instance, that the
following diagram commutes:
\[
\begin{tikzcd}[column sep=large]
R_{1} \arrow[r,"(\pi_{1}j_{1})^\rho"] \arrow[d,"(f_{1}\oplus f_{2})|_{R_{1}}"'] & V_{1} \arrow[d,"f_{1}"]\\
S_{1} \arrow[r,"(\pi_{1}j_{1})^\sigma"'] & W_{1}
\end{tikzcd}
\]
Notice that if $(x,y)\in R_{1}$, then $f_{1}\big((\pi_{1}j_{1})^\rho(x,y)\big)=f_{1}(x)$.
But
$(\pi_{1}j_{1})^\sigma\big((f_{1}\oplus f_{2})|_{R_{1}}(x,y)\big)=(\pi_{1}j_{1})^\sigma(f_{1}(x),f_{2}(y))=f_{1}(x)$.
That is, the diagram indeed commutes. It is easy to see that the diagram
induced by $\beta$,
\[
\begin{tikzcd}[column sep=large]
R_{1} \arrow[r,"(\pi_{2}j_{1})^\rho"] \arrow[d,"(f_{1}\oplus f_{2})|_{R_{1}}"'] & V_{2} \arrow[d,"f_{2}"]\\
S_{1} \arrow[r,"(\pi_{2}j_{1})^\sigma"'] & W_{2}
\end{tikzcd}
\]
also commutes. Together, these correspondences define a functor $\func{G}\colon\lreltt\to\repSk$.
\begin{prop}
\label{pro:G}
If $k$ is an arbitrary field, the functor $\func{G}\colon\lreltt\to\repSk$
is additive, faithful, full and not dense.
\end{prop}
\begin{proof}
The additivity of $\func{G}$ is clear, since $\func{G}$ acts componentwise on morphisms
and preserves biproducts. Let us consider a pair of objects
$\rho=(V_{1},V_{2},R_{1},R_{2})$ and $\sigma=(W_{1},W_{2},S_{1},S_{2})$ in $\lreltt$. We
want to see that the assignment
$\func{G}_{\rho,\sigma}\colon\Hom(\rho,\sigma)\to\Hom(\func{G}(\rho),\func{G}(\sigma))$ is
bijective. If $\func{G}(f)=\func{G}(g)$, then, comparing the components at the vertices
$1$ and $2$, we obtain $f_{1}=g_{1}$ and $f_{2}=g_{2}$, that is, $f=g$. This verifies
the injectivity of $\func{G}_{\rho,\sigma}$, so $\func{G}$ is faithful.

Suppose now that $h=(h_{1},h_{2},h_{3},h_{4})\colon\func{G}(\rho)\to\func{G}(\sigma)$ is a morphism
of representations. The commutativity of the squares induced by the arrows
$\alpha$ and $\beta$ means that
\[
\pi_{1}j_{1}h_{3}=h_{1}\pi_{1}j_{1}\qquad\text{and}\qquad \pi_{2}j_{1}h_{3}=h_{2}\pi_{2}j_{1} .
\]
Hence, if $(x,y)\in R_{1}$, the two coordinates of
$h_{3}(x,y)\in S_{1}\subseteq W_{1}\oplus W_{2}$ are $h_{1}(x)$ and $h_{2}(y)$, that is,
$h_{3}(x,y)=(h_{1}(x),h_{2}(y))$. In particular $(h_{1}(x),h_{2}(y))\in S_{1}$, and
$h_{3}=(h_{1}\oplus h_{2})|_{R_{1}}$. In the same way, the arrows $\gamma$ and
$\delta$ give $(h_{1}\oplus h_{2})(R_{2})\subseteq S_{2}$ and
$h_{4}=(h_{1}\oplus h_{2})|_{R_{2}}$. Therefore $f=(h_{1},h_{2})$ is a morphism from
$\rho$ to $\sigma$ in $\lreltt$, and $\func{G}(f)=h$. This proves the
surjectivity of $\func{G}_{\rho,\sigma}$ and thus, the functor $\func{G}$ is full.

Finally, if $\func{G}$ were dense, then, being full and faithful, it would be an
equivalence of categories. Since $\repSk$ is an abelian category, so
would be $\lreltt$, which contradicts Remark~\ref{not:nonabelian}. Hence
$\func{G}$ is not dense.
\end{proof}

\begin{coro}
\label{cor:equivalence}
The category $\lreltt$ is equivalent to a full subcategory of the category
$\repSk$, namely, the full subcategory $\mathcal{D}$ whose objects are the representations isomorphic to $\func{G}(\rho)$ for some object $\rho$ of $\lreltt$.\hfill\qedsymbol
\end{coro}

The previous corollary tells us that we can regard the category $\lreltt$
as a subcategory of $\repSk$. We would now like to find a
characterization of these objects, seen as images under $\func{G}$. Notice that a representation $V$ is an object of $\cate{D}$ if and only if $V\simeq\func{G}(\rho)$ for
some $\rho$.

\begin{prop}
\label{pro:characterization}
A representation $V=(V_{1},V_{2},V_{3},V_{4},f_{\alpha},f_{\beta},f_{\gamma},f_{\delta})$ of $\carc{S}$ belongs to $\cate{D}$ if and only if the linear maps
\[
\begin{bmatrix} 
f_{\alpha} \\ 
f_{\beta}
\end{bmatrix}
\colon V_{3}\longrightarrow V_{1}\oplus V_{2}
\qquad\text{and}\quad
\begin{bmatrix} 
f_{\gamma} \\ 
f_{\delta}
\end{bmatrix}
\colon V_{4}\longrightarrow V_{1}\oplus V_{2}
\]
are injective.
\end{prop}
\begin{proof}
For $V=\func{G}(\rho)$ with $\rho=(V_{1},V_{2},R_{1},R_{2})$, these maps are
$\left[\begin{smallmatrix}\pi_{1}j_{1}\\ \pi_{2}j_{1}\end{smallmatrix}\right]=j_{1}$ and
$\left[\begin{smallmatrix}\pi_{1}j_{2}\\ \pi_{2}j_{2}\end{smallmatrix}\right]=j_{2}$,
which are injective, and clearly the condition is invariant under
isomorphisms. Conversely, suppose that both maps are injective, and let
$R_{1}$ and $R_{2}$ be their respective images, which are subspaces of
$V_{1}\oplus V_{2}$. Set $\rho=(V_{1},V_{2},R_{1},R_{2})$ and let
$\psi_{3}\colon V_{3}\to R_{1}$ and $\psi_{4}\colon V_{4}\to R_{2}$ be the corestrictions of the two maps above, which are isomorphisms. Then $\psi=(\id{V_{1}},\id{V_{2}},\psi_{3},\psi_{4})\colon V\to\func{G}(\rho)$ is a morphism of representations, since, for instance, $\pi_{1}j_{1}\psi_{3}=f_{\alpha}$ and $\pi_{2}j_{1}\psi_{3}=f_{\beta}$, and it is an isomorphism, since all its components are bijective.
\end{proof}
Using this result, we can give an explicit argument for the non density of $\func{G}$: $S(3)$, the simple representation at the vertex $3$, is not isomorphic to any $\func{G}(\rho)$. See Proposition~\ref{pro:G}.
\begin{prop}
\label{pro:exactness}
\begin{enumerate}
\item\label{ite:Disclosed} The subcategory $\cate{D}$ of $\repSk$ is closed under
subrepresentations and extensions, but not under quotients. In particular,
$\cate{D}$ is a torsion-free class in $\repSk$.

\item\label{ite:Gisleftexact} The functor $\func{G}$ preserves kernels and, in particular, monomorphisms. That is, $\func{G}$ is left exact. However, $\func{G}$ is not exact: it does not preserve epimorphisms nor cokernels.
\end{enumerate}
\end{prop}
\begin{proof}
\ref{ite:Disclosed} If $V'$ is a subrepresentation of $V\in\cate{D}$, the maps of
Proposition~\ref{pro:characterization} for $V'$ are restrictions of those for
$V$, hence injective. If $0\to U\to V\to W\to 0$ is a short exact sequence in
$\repSk$ with $U,W\in\cate{D}$, consider the commutative diagram with exact rows
\[
\begin{tikzcd}
0\arrow[r] & U_{3}\arrow[r]\arrow[d] 
  & V_{3}\arrow[r]\arrow[d] 
  & W_{3}\arrow[r]\arrow[d] & 0\\
0\arrow[r] & U_{1}\oplus U_{2}\arrow[r] 
  & V_{1}\oplus V_{2} \arrow[r] 
  & W_{1}\oplus W_{2} \arrow[r] & 0
\end{tikzcd}
\]
whose vertical maps are those of Proposition~\ref{pro:characterization}. By
the snake lemma, the sequence of kernels
$0\to\Ker(U_{3}\to U_{1}\oplus U_{2})\to\Ker(V_{3}\to V_{1}\oplus V_{2})\to\Ker(W_{3}\to W_{1}\oplus W_{2})$ is exact. Since the outer terms vanish, so does the middle one. The same argument applies to the vertex $4$, so $V\in\cate{D}$. On the other hand, $\func{G}(k,0,k\oplus 0,0)$ belongs to $\cate{D}$, and its quotient by the subrepresentation concentrated at the vertex $1$ is the simple representation at the vertex $3$, which does not belong to $\cate{D}$. Finally, a full subcategory of $\repSk$ closed under subobjects and extensions is a torsion-free class (see, for example, \cite[Chapter~VI]{AssSimSko2006-1}).

\ref{ite:Gisleftexact} Let $f\colon\rho\to\sigma$ be a morphism in $\lreltt$. The kernel of $\func{G}(f)$ in $\repSk$ is computed vertexwise. At the vertex $3$ it is
$\Ker\big((f_{1}\oplus f_{2})|_{R_{1}}\big)=(\Ker f_{1}\oplus\Ker f_{2})\cap R_{1}$, and similarly at the vertex $4$. Comparing with the proof of Proposition~\ref{pro:kernels}, we see that $\func{G}(\Ker f)=\Ker\func{G}(f)$, and
therefore $\func{G}$ preserves kernels and, by Proposition~\ref{pro:epimono}, also monomorphisms. Now consider the epimorphism $\iota$ of
Remark~\ref{not:nonabelian}. The component of $\func{G}(\iota)$ at the vertex $3$ is the map $0\to k\oplus k$, which is not surjective and hence $\func{G}(\iota)$ is not an epimorphism. Since $\iota$ has cokernel $0$ in $\lreltt$, while
$\Coker\func{G}(\iota)\neq 0$, $\func{G}$ does not preserve cokernels either.
\end{proof}

\begin{coro}
\label{cor:exact}
The category $\lreltt$ is an exact category in the sense of Quillen (see~\cite{Qui1973}),
with the exact structure induced from $\repSk$ via $\func{G}$. Its conflations
are precisely the kernel--cokernel pairs $\rho'\xrightarrow{f}\rho\xrightarrow{g}\rho''$, that is, the sequences such that $f_{1},f_{2}$ are injective, $g_{1},g_{2}$ are surjective, $\Ima f_{i}=\Ker g_{i}$, and
\[
R'_{i}=(f_{1}\oplus f_{2})^{-1}(R_{i}),
\qquad 
R''_{i}=(g_{1}\oplus g_{2})(R_{i}),
\qquad
\text{for $i\in\{1,2\}$}.
\]
\end{coro}
\begin{proof}
By Proposition~\ref{pro:exactness}(a), $\cate{D}$ is an extension-closed full
subcategory of the abelian category $\repSk$, hence it inherits an exact
structure whose conflations are the short exact sequences of $\repSk$
with terms in $\cate{D}$ (see \cite[Lemma~10.20]{Buh2010}). Transporting this
structure along the equivalence of Corollary~\ref{cor:equivalence}, a sequence
$\rho'\xrightarrow{f}\rho\xrightarrow{g}\rho''$ is a conflation if and only if
$0\to\func{G}(\rho')\to\func{G}(\rho)\to\func{G}(\rho'')\to 0$ is exact. At the vertices $1$ and
$2$ this means that $0\to V'_{i}\to V_{i}\to V''_{i}\to 0$ is exact. At the vertices
$3$ and $4$, and given the former, it means that $(g_{1}\oplus g_{2})(R_{i})=R''_{i}$
and $(f_{1}\oplus f_{2})(R'_{i})=R_{i}\cap(\Ima f_{1}\oplus\Ima f_{2})$, the latter being
equivalent to $R'_{i}=(f_{1}\oplus f_{2})^{-1}(R_{i})$ because $f_{1}\oplus f_{2}$ is
injective. By Remark~\ref{not:kernels}, these conditions, together with $\Ima f_{i}=\Ker g_{i}$, are exactly the conditions for  $f$ to be a kernel of $g$ and for $g$ to be a cokernel of $f$.
\end{proof}

\begin{nota}
The inclusion of $\cate{D}$ in $\repSk$ has a left adjoint, which sends a
representation $V$ to
$\big(V_{1},V_{2},\Ima\left[\begin{smallmatrix}f_{\alpha}\\ f_{\beta}\end{smallmatrix}\right],
\Ima\left[\begin{smallmatrix}f_{\gamma} \\ f_{\delta}\end{smallmatrix}\right]\big)$,
that is, to the quotient of $V$ by its torsion part. This explains the
description of cokernels in Proposition~\ref{pro:kernels}: the cokernel of $f$
in $\lreltt$ is obtained by computing the cokernel of $\func{G}(f)$ in
$\repSk$ and then applying this left adjoint.
\end{nota}

\section{Classification of pairs of linear relations}
\label{sec:classification}

In this section we use the functor $\func{G}$ to obtain the indecomposable objects
of $\lreltt$ from the indecomposable representations of $\carc{S}$, which are
known (see~\cite{Naz1967,DlaRin1976} and also \cite{DorMed2025,DorMed2026}). We denote by $\Ind\carc{S}$ ($\Ind\lreltt$, respectively) the set of isomorphism classes of indecomposable objects of $\repSk$ (of $\lreltt$, respectively).

Given a representation $V$ of $\carc{S}$ and ordered bases of $V_{1},\ldots,V_{4}$, a \textdef{matrix presentation} of $V$ is a block matrix having the form
\[
\renewcommand\arraystretch{1.2}
\begin{array}{|c|c|}\hline [f_{\alpha}] & [f_{\gamma}] \\ \hline [f_{\beta}] & [f_{\delta}] \\ \hline\end{array},
\]
whose horizontal blocks have $\dim_{k}V_{1}$ and $\dim_{k}V_{2}$ rows and whose vertical blocks have $\dim_{k}V_{3}$ and $\dim_{k}V_{4}$ columns. Two
representations are isomorphic if and only if their matrix presentations are
related by the transformations described in Example~\ref{ej:matrix}. Moreover,
if $\rho=(V_{1},V_{2},R_{1},R_{2})$, the upper and lower blocks of $M_{R_{1}}$ are the matrices of $\pi_{1}j_{1}$ and $\pi_{2}j_{1}$, and similarly for $R_{2}$, that
is, \emph{the matrix presentations of $\rho$ are exactly the matrix presentations of $\func{G}(\rho)$}.

\subsection*{Symmetries}
If a pair of linear relations $\rho=(V_{1},V_{2},R_{1},R_{2})$ is indecomposable, so are $(V_{1},V_{2},R_{2},R_{1})$ and $(V_{2},V_{1},R_{1}^{-1},R_{2}^{-1})$. In terms of
matrix presentations, the first one is obtained by interchanging the two
vertical blocks, and the second one by interchanging the two horizontal
blocks. Under $\func{G}$ they correspond to the automorphisms of $\carc{S}$
interchanging the vertices $3$ and $4$, and $1$ and $2$, respectively. The
classification below is given up to these symmetries.

\begin{teor}
\label{teo:bijection}
\begin{enumerate}
\item\label{ite:bijection} An indecomposable representation $V$ of $\carc{S}$ belongs to $\mathcal{D}$ if and only if $V\not\simeq S(3)$ and $V\not\simeq S(4)$. Equivalently, if and only if the columns of each vertical block of a matrix representation of $V$ are linearly independent. Consequently, the functor $\func{G}$ induces a bijection between the set of isomorphism
classes of indecomposable objects of $\lreltt$ and the set
$\Ind_{\func{G}}\carc{S}=\Ind\carc{S} - \{[S(3)],[S(4)]\}$.

\item\label{ite:allindecomposable} Given two finite-dimensional \knob{vector} spaces $V_{1}$ and $V_{2}$, all indecomposable pairs of linear relations $(V_{1},V_{2},R_{1},R_{2})$ are exhausted, up to isomorphism and up to the symmetries described above, by the seven types of matrix presentations given in Figure~\ref{fig:twolinear}.
\end{enumerate}
\end{teor}
\begin{proof}[Proof of \normalfont\ref{ite:bijection}]
Both $\lreltt$ (Theorem~\ref{teo:KS}) and $\repSk$ are Krull--Schmidt categories, so a non-zero object is indecomposable if and only if its endomorphism ring is local. Since, according to Proposition~\ref{pro:G}, $\func{G}$ is full and faithful, it induces ring isomorphisms $\Hom(\rho,\rho)\simeq\Hom(\func{G}(\rho),\func{G}(\rho))$ and reflects isomorphisms. Hence $\rho$ is indecomposable if and only if $\func{G}(\rho)$ is, and $\rho\simeq\rho'$ if and only if $\func{G}(\rho)\simeq\func{G}(\rho')$. Therefore $[\rho]\mapsto[\func{G}(\rho)]$ is a bijection between the indecomposable pairs of linear relations and the indecomposable representations lying in $\cate{D}$. By Proposition~\ref{pro:characterization}, $V\in\cate{D}$ if and only if $\left[\begin{smallmatrix}f_{\alpha}\\ f_{\beta}\end{smallmatrix}\right]$ and
$\left[\begin{smallmatrix}f_{\gamma}\\ f_{\delta}\end{smallmatrix}\right]$ are
injective, that is, if and only if the columns of each vertical block of a matrix presentation of $V$ are linearly independent.

Finally, if $V$ is indecomposable, does not belong to $\mathcal{D}$, and $0\neq v\in\Ker\left[\begin{smallmatrix}f_{\alpha}\\ f_{\beta}\end{smallmatrix}\right]$, choose $C\subseteq V_{3}$ with
$V_{3}=kv\oplus C$. Since no arrow ends at the vertex $3$, $V$ is the direct
sum of the subrepresentation $(0,0,kv,0)\simeq S(3)$ and the subrepresentation
obtained by replacing $V_{3}$ by $C$, hence $V\simeq S(3)$. Similarly, a
non-zero kernel at the vertex $4$ forces $V\simeq S(4)$. Clearly $S(3)$ and
$S(4)$ are not in $\cate{D}$, which completes the proof of \ref{ite:bijection}.
\end{proof}

\begin{nota}
\label{not:HomS3}
Let $V$ be a representation of $\carc{S}$. A morphism $S(3)\to V$ is determined by the image $v\in V_{3}$ of $1\in k$, and the commutativity conditions for $\alpha$ and $\beta$ say exactly that $f_{\alpha}(v)=0=f_{\beta}(v)$. Hence, 
\[
\Hom(S(3),V)\simeq 
\Ker\left[\begin{smallmatrix}f_{\alpha}\\ f_{\beta}\end{smallmatrix}\right] 
\quad\text{and, similarly,}\quad 
\Hom(S(4),V)\simeq 
\Ker\left[\begin{smallmatrix}f_{\gamma}\\ f_{\delta}\end{smallmatrix}\right]. 
\]
By Proposition~\ref{pro:characterization}, the representation $V$ belongs to $\mathcal{D}$ if and only if $\Hom(S(3),V)=0=\Hom(S(4),V)$.
\end{nota}

\subsection*{Explicit classification of indecomposables}
The mechanism underlying the classification can be schematically summarized
as follows:
\[
\Ind\carc{S}\longrightarrow
\Ind_{\func{G}}\carc{S}=\Ind\carc{S} - \{[S(3)],[S(4)]\}
\xrightarrow{\ \func{G}^{-1}\ }
\Ind\lreltt .
\]
That is, we take the list of indecomposable representations of $\carc{S}$, keep
those whose matrix presentations have linearly independent columns in each
vertical block, and read each such matrix as the matrix presentation of a pair
of linear relations. We now introduce the notation that will be used.

\begin{nota}
\label{not:notation}
For an integer $n\geq 1$, the matrices $\iup$, $\ido$ are the $(n+1)\times n$ matrices obtained by adjoining a row of zeros above, below, the identity matrix $I_{n}$. Analogously, the matrices $\iri$, $\ile$ are the $n\times (n+1)$ matrices obtained by adjoining a column of zeros to the right, to the left, of the identity matrix $I_{n}$. For $n=0$, the matrices $\iup[0]$ and $\ido[0]$ are equal and they are \textquote{formal} matrices having one row and zero columns, and representing the linear operator $0\to k$. The matrices $\iri[0]$ and $\ile[0]$ are also equal and are \textquote{formal} matrices having zero rows and one column, and representing the linear operator $k\to 0$.

We will also use the following standard canonical matrices. By $F_n(p^{s}(t))$ we will denote the Frobenius cell, also called rational canonical form cell, of order $n$ having the minimal polynomial $p^{s}(t)$, where $p(t)$ is monic and irreducible. In other words, $F_n(p^{s}(t))$ is the companion matrix of $p^{s}(t)$ (in particular, $n=s\cdot\deg p(t)$).

We denote by $J^{+}_{n}(0)$ the Jordan block of order $n$ with  eigenvalue $0$ and entries $1$ above the main diagonal.
\end{nota}

\begin{proof}[Proof of Theorem~\ref{teo:bijection}\ref{ite:allindecomposable}]
By the classification of the indecomposable representations of Euclidean quivers of type $\widetilde{A}_{n}$ (see~\cite{Naz1967,DlaRin1976} and also ~\cite{DorMed2025,DorMed2026} for the explicit matrix presentations used here), up to the symmetries above, the indecomposable
representations of $\carc{S}$ are those given by the matrix presentations in Figure~\ref{fig:twolinear}, but for type $\mathrm{IV}^{\ast}$ we also allow $n=0$, which gives $S(4)$ (see Remark~\ref{not:notation}). By part \ref{ite:bijection}, $S(4)$, and its symmetric counterpart $S(3)$, must be discarded and it suffices to check that every matrix in Figure~\ref{fig:twolinear} has linearly independent columns in each vertical block.

In every vertical block, except the right ones of types $\mathrm{IV}$ and $\mathrm{IV}^{\ast}$, one of the two submatrices is an identity matrix with the same number of columns as the block, so its columns are linearly independent. In the right block of $\mathrm{IV}$, the submatrix $\iup$ has rank $n$, equal to its number of columns, so again the condition is valid. Finally, the columns at the right block of $\mathrm{IV}^{\ast}$  are $(0,e_{1})$, $(e_{1},e_{2}),\ldots,(e_{n-1},e_{n})$, $(e_{n},0)$, where $\{e_{1},\ldots,e_{n}\}$ is the canonical basis of $k^{n}$, and they are clearly linearly independent for $n\geq 1$.
\end{proof}

\begin{ejem}
Reading some of the matrices of Figure~\ref{fig:twolinear} for small $n$, from types $\mathrm{III}$ and $\mathrm{III}^{\ast}$ with $n=0$, we obtain the indecomposable pairs $(k,0,0,0)$ and $(0,k,0\oplus k,0\oplus k)$, which, together with their symmetric ones, are the indecomposable projective and injective objects of Propositions~\ref{pro:projectives} and~\ref{pro:injectives}. And, from types $\mathrm{II}$ and $\mathrm{IV}$ with $n=0$, and $\mathrm{IV}^{\ast}$ with $n=1$,  we get  $(k,0,k\oplus 0,0)$, $(k,k,\Delta,0)$ and $(k,k,\Delta,k\oplus k)$, respectively, where
$\Delta=\{(x,x)\mid x\in k\}$. Also, for $V=k^{n}$, type $\mathrm{0}$ gives $(V,V,\Delta_{V},\{(Fy,y)\mid y\in V\})$ with $F=F_{n}(p^{s}(t))$, where $\Delta_{V}$ is the diagonal of $V\oplus V$.
\end{ejem}

\begin{figure}
\[
\renewcommand\arraystretch{1.2}
\begin{tabular}{%
  |>{\centering\arraybackslash}p{%
    \dimexpr0.4\textwidth-2\tabcolsep-1.5\arrayrulewidth\relax}|
  >{\centering\arraybackslash}p{%
    \dimexpr0.4\textwidth-2\tabcolsep-1.5\arrayrulewidth\relax}|
}
\multicolumn{2}{c}{\normalfont Regular:} \\
\hline
\multicolumn{2}{|>{\centering\arraybackslash}p{%
    \dimexpr0.8\textwidth\relax}|}{\rlap{$\mathrm{0}=\mathrm{0}^{\ast}$}
    \medskip 
  \tvermatrix[remember picture,baseline=(current bounding box.center)]{I_{n}}{|[text width=4.5em]|F_{n}(p^{s}(t))}{I_{n}}{|[text width=4.5em]|I_{n}}{1}{2LR1}%
  \tikz[remember picture,overlay]{
    \node[anchor=west,outer sep=0pt,inner sep=0pt] at (2LR1.east)
  {\,, $p(t)\neq t$};}%
}   
\\
\hline
\rlap{$\mathrm{I}=\mathrm{I}^{\ast}$}\par\medskip 
  \tvermatrix[remember picture,baseline=(current bounding box.center)]{I_{n}}{J ^{+}_{n}(0)}{I_{n}}{I_{n}}{1}{2LR2}%
&
  \rlap{$\mathrm{II}=\mathrm{II}^{\ast}$}\par\medskip 
  \tvermatrix[remember picture,baseline=(current bounding box.center)]{I_{n+1}}{\ido}{\ile}{I_{n}}{0}{2LR3}
\\
\hline
\end{tabular}
\]
\[
\renewcommand\arraystretch{1.2}
\begin{tabular}{%
  |>{\centering\arraybackslash}p{%
    \dimexpr0.4\textwidth-\tabcolsep-1.5\arrayrulewidth\relax}|
  >{\centering\arraybackslash}p{%
    \dimexpr0.4\textwidth-\tabcolsep-1.5\arrayrulewidth\relax}|
}
\multicolumn{2}{c}{\normalfont Non-regular:} \\
\hline
\rlap{$\mathrm{III}$}\par\medskip 
  \tvermatrix[remember picture,baseline=(current bounding box.center)]{\iup}{\ido}{I_{n}}{I_{n}}{0}{2LR4}%
&
  \rlap{$\mathrm{III}^{\ast}$}\par\medskip 
  \tvermatrix[remember picture,baseline=(current bounding box.center)]{\ile}{\iri}{I_{n+1}}{I_{n+1}}{0}{2LR5}%
\\
\hline
  \rlap{$\mathrm{IV}$}\par\medskip 
  \tvermatrix[remember picture,baseline=(current bounding box.center)]{I_{n+1}}{\iup}{I_{n+1}}{\ido}{0}{2LR6}%
&
  \rlap{$\mathrm{IV}^{\ast}$}\par\medskip 
  \tvermatrix[remember picture,baseline=(current bounding box.center)]{I_{n}}{\ile}{I_{n}}{\iri}{1}{2LR7}%
\\
\hline
\end{tabular}
\]
\caption{Indecomposable representations for pairs of linear relations. Here, $X^{\ast}$ denotes the type formed by the duals of the objects of type $X$.}
\label{fig:twolinear}
\end{figure}

\section{Almost split sequences and the Auslander--Reiten quiver}
\label{sec:AR}
In this section we show that the category $\lreltt$, endowed with the exact
structure of Corollary~3.6, has almost split sequences, and we describe its
Auslander--Reiten quiver. As we shall see, everything follows from the
corresponding facts for $\repSk$, thanks to the very simple observation that the
subcategory $\mathcal{D}$ misses only two indecomposable representations
of $\carc{S}$, namely $S(3)$ and $S(4)$.

Throughout, we denote by $\tau=\tau_{\carc{S}}$ the
Auslander--Reiten translation of $\repSk$. Since the vertices $3$ and $4$ are
sources, we have $I(3)=S(3)$ and $I(4)=S(4)$. We write
$\Delta=\{(x,x)\mid x\in k\}\subseteq k\oplus k$ for the diagonal, and for an
object $\rho=(V_{1},V_{2},R_{1},R_{2})$ of $\lreltt$ we let
\[
\Dim\rho=(\dim_{k}V_{1},\dim_{k}V_{2},\dim_{k}R_{1},\dim_{k}R_{2}),
\]
which is precisely the dimension vector of $\func{G}(\rho)$. In the diagrams below we
write $\Dim\rho$ simply as a string of four digits. For instance, $1112$ represents $(1,1,1,2)$.

Let us now recall the relevant notions for the exact category $\lreltt$. Since, according to Proposition~\ref{pro:exactness}, $\mathcal{D}$ is closed under extensions, Corollary~\ref{cor:exact} tells us that the conflations $\sigma\to\varepsilon\to\rho$ in $\lreltt$ correspond, via $G$, to the short exact sequences $0\to G(\sigma)\to E\to G(\rho)\to 0$ in $\repSk$. In particular,
\[
\Ext^{1}_{\lreltt}(\rho,\sigma)\simeq
\Ext^{1}_{\repSk} \bigl(G(\rho),G(\sigma)\bigr)
\]
for all objects $\rho,\sigma$ of $\lreltt$. An object $\rho$ is \emph{$\Ext$-projective} (respectively, \emph{$\Ext$-injective}) if every conflation ending (respectively, starting) at $\rho$ splits, that is, if $\Ext^{1}_{\lreltt}(\rho,-)=0$ (respectively, $\Ext^{1}_{\lreltt}(-,\rho)=0$). A conflation
\[
\sigma\xlongrightarrow{f}\varepsilon\xlongrightarrow{g}\rho
\] 
is an \emph{almost split sequence} if $\sigma$ and $\rho$ are indecomposable, $f$ is left almost split and $g$ is right almost split. Recall that $g$ is \emph{right almost split} if it is not a retraction and every morphism $h\colon\theta\to\rho$ which is not a retraction factors through $g$, and dually for \emph{left almost split} morphisms.

In what follows we use the Auslander--Reiten formulae (see
\cite[Chapter~IV, Theorem~2.13]{AssSimSko2006-1}): for representations $V$ and $W$ of $\carc{S}$,
\begin{equation}
\label{eq:ARformulas}
\Ext^{1}_{\repSk}(V,W)\simeq
D\underline{\Hom}(\tau^{-1}W,V)\simeq
D\overline{\Hom}(W,\tau V),
\end{equation}
where $D=\operatorname{Hom}_k(-,k)$, and $\underline{\operatorname{Hom}}$
(respectively, $\overline{\operatorname{Hom}}$) denotes the space of morphisms
modulo those factoring through a projective (respectively, an injective)
representation.

Let us consider the following eight objects of $\lreltt$:
\[
\begin{aligned}
  \mathfrak{p}_{1}&=(k,0,0,0), &
  \mathfrak{p}_{2}&=(0,k,0,0),\\
  \mathfrak{p}_{3}&=(k,k,\Delta,0), &
  \mathfrak{p}_{4}&=(k,k,0,\Delta),\\
  \mathfrak{i}_{1}&=(k,0,k\oplus 0,k\oplus 0), &
  \mathfrak{i}_{2}&=(0,k,0\oplus k,0\oplus k),\\
  \mathfrak{i}_{3}&=(k,k,\Delta,k\oplus k), &
  \mathfrak{i}_{4}&=(k,k,k\oplus k,\Delta).
\end{aligned}
\]
Notice that in $\mathfrak{i}_{1}$ and $\mathfrak{i}_{2}$ both relations are the
full relations $V_{1}\oplus V_{2}$. Each of these objects is indecomposable: for
$\mathfrak{p}_{1},\mathfrak{p}_{2},\mathfrak{i}_{1},\mathfrak{i}_{2}$ this is clear, and
for the remaining four, an endomorphism $(a,b)\in k\times k$ must satisfy
$(a\oplus b)(\Delta)\subseteq\Delta$, that is, $a=b$, hence the endomorphism
ring is $k$.

\begin{prop}
\label{pro:Extproj}
\begin{enumerate}
\item\label{ite:extprojective} $\func{G}(\mathfrak{p}_j)\simeq P(j)$ for $j\in\{1,2,3,4\}$, and $\mathfrak{p}_{1},\mathfrak{p}_{2},\mathfrak{p}_{3},\mathfrak{p}_{4}$ are, up to isomorphism, all the indecomposable $\Ext$-projective objects of $\lreltt$.

\item\label{ite:extinjective} $\func{G}(\mathfrak{i}_{1})\simeq I(1)$, $\func{G}(\mathfrak{i}_{2})\simeq I(2)$, $\func{G}(\mathfrak{i}_{3})\simeq\tau S(3)$ and $\func{G}(\mathfrak{i}_{4})\simeq\tau S(4)$, and $\mathfrak{i}_{1},\mathfrak{i}_{2},\mathfrak{i}_{3},\mathfrak{i}_{4}$ are, up to isomorphism, all the indecomposable $\Ext$-injective objects of $\lreltt$.
\end{enumerate}
\end{prop}
\begin{proof}
\ref{ite:extprojective} The isomorphisms $\func{G}(\mathfrak{p}_j)\simeq P(j)$ follow directly from the definitions. For instance, $P(3)$ has the space $k$ at the vertices $1$, $2$, and $3$, the identity at the arrows $\alpha$ and $\beta$, and zero at the
vertex $4$, and the image of $\left[\begin{smallmatrix}1\\ 1\end{smallmatrix}\right]\colon k\to k\oplus k$ is $\Delta$. Since the $P(j)$ are projective in $\repSk$, each $\mathfrak{p}_j$ is $\Ext$-projective. Conversely, let $\rho$ be an indecomposable object such that $V=\func{G}(\rho)$ is not projective. Then $\tau V$ is indecomposable and not injective. In particular $\tau V\not\simeq S(3)$ and $\tau V\not\simeq S(4)$, and so $\tau V$ belongs to $\mathcal{D}$ by Theorem~\ref{teo:bijection}\ref{ite:bijection}. By formulae \eqref{eq:ARformulas},
\[
\Ext^{1}_{\repSk}(V,\tau V)\simeq
D\overline{\End}(\tau V)\neq 0,
\]
because the identity of $\tau V$ does not factor through an injective representation. Hence $\rho$ is not $\Ext$-projective.

\ref{ite:extinjective} The representations $I(1)$ and $I(2)$ have dimension vectors $(1,0,1,1)$ and $(0,1,1,1)$, with the identity at the arrows $\alpha,\gamma$ and $\beta,\delta$, respectively. This gives $\func{G}(\mathfrak{i}_{1})\simeq I(1)$ and
$\func{G}(\mathfrak{i}_{2})\simeq I(2)$, and both objects are $\Ext$-injective, $I(1)$ and
$I(2)$ being injective.

Let us compute $\tau S(3)$. The minimal left almost split morphism starting at
the injective $I(1)$ is the canonical projection $I(1)\to \bigl( I(1)/\soc I(1) \bigr)\simeq S(3)\oplus S(4)$, and similarly for $I(2)$. Hence $I(1)$ and $I(2)$ are immediate predecessors of $S(3)$ in the Auslander--Reiten quiver of $\repSk$, and therefore both are direct summands of the middle term $E$ of the almost split sequence 
\[
0\to\tau S(3)\to E\to S(3)\to 0.
\]
The Coxeter transformation of $\repSk$ gives $\Dim\tau S(3)=(1,1,1,2)$, so
\[
\Dim E = \Dim\tau S(3) + \Dim S(3) = (1,1,2,2)
= \Dim\bigl( I(1)\oplus I(2) \bigr).
\]
Hence $E\simeq I(1)\oplus I(2)$, and the morphism $E\to S(3)$ is, up to automorphisms of $I(1)$ and $I(2)$, the sum of the canonical projections. 
Let $e$ and $e'$ be the basis vectors of
$I(1)$ and $I(2)$ at the vertex $3$, and $u$ and $u'$ those at the vertex $4$.
The kernel of $E\to S(3)$ is spanned by $e-e'$ at the vertex $3$ and by $u,u'$
at the vertex $4$, and is the whole space at the vertices $1$ and $2$. Viewing
the maps of Proposition~\ref{pro:characterization} as inclusions into $V_{1}\oplus V_{2}=k\oplus k$, we see that $e-e'\mapsto(1,-1)$ and that $u,u'$ span $k\oplus k$. Thus
$\tau S(3)\simeq G\bigl(k,k,k(1,-1),k\oplus k\bigr)$, and the isomorphism
$(1_k,-1_k)$ in $\lreltt$ shows that $\bigl(k,k,k(1,-1),k\oplus k\bigr)\simeq\mathfrak{i}_{3}$. In the same way, $\tau S(4)\simeq G(\mathfrak{i}_{4})$.

Now, for every object $\sigma$ of $\lreltt$, formulae \eqref{eq:ARformulas} and
Remark~\ref{not:HomS3} give
\[
\Ext^{1}_{\lreltt}(\sigma,\mathfrak{i}_{3})\simeq
\Ext^{1}_{\repSk}\bigl(G(\sigma),\tau S(3)\bigr)\simeq
D\underline{\Hom}\bigl(S(3),G(\sigma)\bigr)=0,
\]
so $\mathfrak{i}_{3}$ is $\Ext$-injective, and analogously so is $\mathfrak{i}_{4}$.

Conversely, let $\sigma$ be an indecomposable object such that $W=G(\sigma)$
is isomorphic neither to $I(1)$, $I(2)$, $\tau S(3)$ nor to $\tau S(4)$. Since
$I(3)$ and $I(4)$ do not belong to $\mathcal{D}$, $W$ is not injective, and so $\tau^{-1}W$ is
indecomposable and not projective. Moreover, $\tau^{-1}W\not\simeq S(3)$ and $\tau^{-1}W\not\simeq S(4)$, hence $\tau^{-1}W$ belongs to $\mathcal{D}$ by Theorem~\ref{teo:bijection}\ref{ite:bijection}. By formulae \eqref{eq:ARformulas},
\[
\Ext^{1}_{\repSk}(\tau^{-1}W,W)\simeq
D\underline{\End}(\tau^{-1}W)\neq 0,
\]
and therefore $\sigma$ is not $\Ext$-injective.
\end{proof}

\begin{nota}
\label{not:compare}
It is worth comparing Proposition~\ref{pro:Extproj} with
Propositions~2.10 and~2.11, where projectivity and injectivity are taken with
respect to all epimorphisms and all monomorphisms of $\lreltt$. The objects
$\mathfrak{p}_{1},\mathfrak{p}_{2}$ (respectively, $\mathfrak{i}_{1},\mathfrak{i}_{2}$)
are exactly the indecomposable projective (respectively, injective) objects of
Proposition~2.10 (respectively, Proposition~2.11), whereas
$\mathfrak{p}_{3},\mathfrak{p}_{4}$ and $\mathfrak{i}_{3},\mathfrak{i}_{4}$ are
$\Ext$-projective and $\Ext$-injective, but neither projective nor injective in the
former sense. Notice also that the duality $\rho\mapsto\rho^{*}$ of Proposition~\ref{pro:dual} interchanges both families:
\[
\mathfrak{p}_{1}^{*}\simeq\mathfrak{i}_{2},\qquad
\mathfrak{p}_{2}^{*}\simeq\mathfrak{i}_{1},\qquad
\mathfrak{p}_{3}^{*}\simeq\mathfrak{i}_{3},\qquad
\mathfrak{p}_{4}^{*}\simeq\mathfrak{i}_{4}.
\]
For instance, $\Delta^{*}=\{(f,g)\mid f(x)=g(x)\text{ for all }x\in k\}=\Delta$
and $0^{*}=k\oplus k$, which gives $\mathfrak{p}_{3}^{*}\simeq\mathfrak{i}_{3}$.
\end{nota}

\begin{teor}
\label{teo:AS}
The exact category $\lreltt$ has almost split sequences. More precisely:
\begin{enumerate}
\item\label{ite:assrho} For every indecomposable object $\rho$ which is not $\Ext$-projective
there exists an almost split sequence
$\sigma\xrightarrow{f}\varepsilon\xrightarrow{g}\rho$ in $\lreltt$, and
$0\to \func{G}(\sigma)\to \func{G}(\varepsilon)\to \func{G}(\rho)\to 0$ is the almost split sequence of $\repSk$ ending at $\func{G}(\rho)$.

\item\label{ite:asssigma} For every indecomposable object $\sigma$ which is not
$\Ext$-injective there exists an almost split sequence
$\sigma\xrightarrow{f}\varepsilon\xrightarrow{g}\rho$ in $\lreltt$, and
$0\to \func{G}(\sigma)\to \func{G}(\varepsilon)\to \func{G}(\rho)\to 0$ is the almost split sequence of $\repSk$ starting at $\func{G}(\sigma)$.
\end{enumerate}
In particular, the Auslander--Reiten translation $\tau_{\mathcal{L}}$ of
$\lreltt$ satisfies $\func{G}(\tau_{\mathcal{L}}\rho)\simeq\tau\func{G}(\rho)$ for every
indecomposable non-$\Ext$-projective object $\rho$.
\end{teor}
\begin{proof}
\ref{ite:assrho} By Proposition~\ref{pro:Extproj}\ref{ite:extprojective}, $V=\func{G}(\rho)$ is an indecomposable
non-projective representation, so there is an almost split sequence
$0\to\tau V\to E\to V\to 0$ in $\repSk$. As in the proof of
Proposition~\ref{pro:Extproj}, $\tau V$ belongs to $\mathcal{D}$, and so does
$E$, since $\mathcal{D}$ is closed under extensions, thanks to Proposition~\ref{pro:exactness}. By Corollaries~\ref{cor:equivalence} and~\ref{cor:exact}, this sequence is isomorphic to the image under $\func{G}$ of
a conflation $\sigma\xrightarrow{f}\varepsilon\xrightarrow{g}\rho$ in $\lreltt$.

Let us see that $g$ is right almost split. Since $\func{G}(g)$ is not a retraction, neither is $g$, because functors preserve retractions. Let $h\colon\theta\to\rho$ be a morphism which is not a
retraction. Then $\func{G}(h)$ is not a retraction either, and so it factors through
$\func{G}(g)$, say $\func{G}(h)=\func{G}(g)\,u$ for some $u\colon \func{G}(\theta)\to \func{G}(\varepsilon)$. Since $\func{G}$ is full, $u=\func{G}(u')$ for some morphism $u'\colon\theta\to\varepsilon$, and since $\func{G}$ is faithful, $h=gu'$. Analogously, $f$ is left almost split, and $\sigma$ and $\rho$ are indecomposable because $\func{G}(\sigma)$ and $\func{G}(\rho)$ are. This shows that the conflation is an almost split sequence.

\ref{ite:asssigma} By Proposition~\ref{pro:Extproj}\ref{ite:extinjective}, $W=\func{G}(\sigma)$ is not injective, $\tau^{-1}W\not\simeq S(3)$ and $\tau^{-1}W\not\simeq S(4)$, so that the almost split sequence $0\to W\to E'\to\tau^{-1}W\to 0$ of $\repSk$ has all its terms in $\mathcal{D}$. The rest of the argument is the same as in~\ref{ite:assrho}.
\end{proof}

Recall that the \emph{Auslander--Reiten quiver} $\Gamma(\lreltt)$ has as vertices
the isomorphism classes of indecomposable objects of $\lreltt$, an arrow
$[\theta]\to[\rho]$ for each irreducible morphism $\theta\to\rho$, counted with
the usual multiplicity, and it is a translation quiver with translation
$\tau_{\mathcal{L}}$, defined on the vertices which are not $\Ext$-projective.

\begin{teor}
\label{teo:ARquiver}
The functor $\func{G}$ identifies $\Gamma(\lreltt)$ with the full translation subquiver of the Auslander--Reiten quiver $\Gamma(\repSk)$ obtained by deleting the two vertices $[S(3)]$ and $[S(4)]$. Consequently, $\Gamma(\lreltt)$ consists of the following components:
\begin{enumerate}
\item\label{ite:posprojective} The postprojective component of $\Gamma(\repSk)$, unchanged (see Figure~\ref{fig:preproj}). Its $\Ext$-projective vertices are
$\mathfrak{p}_{1},\dots,\mathfrak{p}_{4}$.

\item\label{ite:regular} All the regular components of $\Gamma(\repSk)$, unchanged, namely: the homogeneous tubes, and two tubes of rank $2$, $\mathcal{T}_{a}$ and $\mathcal{T}_{b}$, whose $\tau_{\mathcal{L}}$-orbits of regular simple objects are
\[
\bigl\{(k,0,k\oplus 0,0),\ (0,k,0,0\oplus k)\bigr\}
\quad\text{and}\quad
\bigl\{(k,0,0,k\oplus 0),\ (0,k,0\oplus k,0)\bigr\},
\]
respectively (see Figure~\ref{fig:regular}).

\item\label{ite:preinjective} The preinjective component of $\Gamma(\repSk)$ with the vertices $[S(3)]$ and $[S(4)]$ deleted (see Figure~\ref{fig:preinj}). Its $\Ext$-injective vertices are $\mathfrak{i}_{1},\mathfrak{i}_{2},\mathfrak{i}_{3},\mathfrak{i}_{4}$. The objects $\mathfrak{i}_{1}$ and $\mathfrak{i}_{2}$ are sinks of $\Gamma(\lreltt)$.
\end{enumerate}
\end{teor}
\begin{proof}
Let $\rho$ be an indecomposable object of $\lreltt$. We claim that $\func{G}$ sends a minimal right almost split morphism ending at $\rho$ in $\lreltt$ to a minimal right almost split morphism ending at $\func{G}(\rho)$ in $\repSk$. If $\rho$ is not
$\Ext$-projective, this follows from Theorem~\ref{teo:AS}\ref{ite:assrho}. Otherwise
$\func{G}(\rho)\simeq P(j)$ for some $j$, and the minimal right almost split morphism
ending at $P(j)$ is the inclusion $\rad P(j)\to P(j)$. Since
$\mathcal{D}$ is closed under subrepresentations, according to Proposition~\ref{pro:exactness}, $\rad P(j)$ belongs to $\mathcal{D}$, and the argument in the proof of Theorem~\ref{teo:AS} shows that the corresponding morphism of $\lreltt$ is right almost split. Since the irreducible morphisms ending at an indecomposable object, together with their multiplicities, are determined by the minimal right almost split morphism ending at it, the arrows of $\Gamma(\lreltt)$ correspond exactly to the arrows of $\Gamma(\repSk)$ between vertices different from $[S(3)]$ and $[S(4)]$. By Theorem~\ref{teo:AS}, the translations also correspond, and the first statement follows from Theorem~\ref{teo:bijection}\ref{ite:bijection}.

Since $S(3)$ and $S(4)$ are injective, they lie in the preinjective component of
$\Gamma(\repSk)$, and therefore the postprojective and the regular components are not affected. The description of the regular components of $\repSk$ is classical (see \cite{DlaRin1976,SimSko2007-2}): the two non-homogeneous tubes have rank $2$, and their regular simple representations have dimension vectors $(1,0,1,0)$, $(0,1,0,1)$ and $(1,0,0,1)$, $(0,1,1,0)$, which correspond to the objects listed in~(b). Finally, the immediate successors of $\mathfrak{i}_{1}$ and $\mathfrak{i}_{2}$ in $\Gamma(\repSk)$ are exactly $S(3)$ and $S(4)$, as we saw in the proof of Proposition~\ref{pro:Extproj}, hence $\mathfrak{i}_{1}$ and $\mathfrak{i}_{2}$ become sinks of $\Gamma(\lreltt)$.
\end{proof}

\begin{figure}[ht]
\centering
\begin{tikzcd}[column sep=1.6em, row sep=2.2em]
1000 \arrow[r] \arrow[dr] &
1110 \arrow[r] \arrow[dr] &
1211 \arrow[r] \arrow[dr] &
2212 \arrow[r] \arrow[dr] &
3222 \arrow[r] \arrow[dr] &
3332 \arrow[r] \arrow[dr] & \cdots \\
0100 \arrow[r] \arrow[ur] &
1101 \arrow[r] \arrow[ur] &
2111 \arrow[r] \arrow[ur] &
2221 \arrow[r] \arrow[ur] &
2322 \arrow[r] \arrow[ur] &
3323 \arrow[r] \arrow[ur] & \cdots
\end{tikzcd}
\caption{The postprojective component of $\Gamma(\lreltt)$. Each vertex is
labelled by $\Dim\rho=(\dim_k V_{1},\dim_k V_{2},\dim_k R_{1},\dim_k R_{2})$. The
first two columns are $\mathfrak{p}_{1},\mathfrak{p}_{2}$ and
$\mathfrak{p}_{3},\mathfrak{p}_{4}$, and $\tau_{\mathcal{L}}^{-1}$ is the shift by two
columns to the right. In general,
$\Dim\tau_{\mathcal{L}}^{-m}\mathfrak{p}_{1}=m\mathbf{h}+\mathbf{e}_{1}$ or
$m\mathbf{h}+\mathbf{e}_{2}$ according as $m$ is even or odd, and
$\Dim\tau_{\mathcal{L}}^{-m}\mathfrak{p}_{3}=(m+1)\mathbf{h}-\mathbf{e}_{4}$ or
$(m+1)\mathbf{h}-\mathbf{e}_{3}$ according as $m$ is even or odd, where
$\mathbf{h}=(1,1,1,1)$ and $\mathbf{e}_j$ is the $j$-th canonical vector.
For $\mathfrak{p}_{2}$ and $\mathfrak{p}_{4}$ interchange $\mathbf{e}_{1},\mathbf{e}_{2}$
and $\mathbf{e}_{3},\mathbf{e}_{4}$, respectively.}
\label{fig:preproj}
\end{figure}
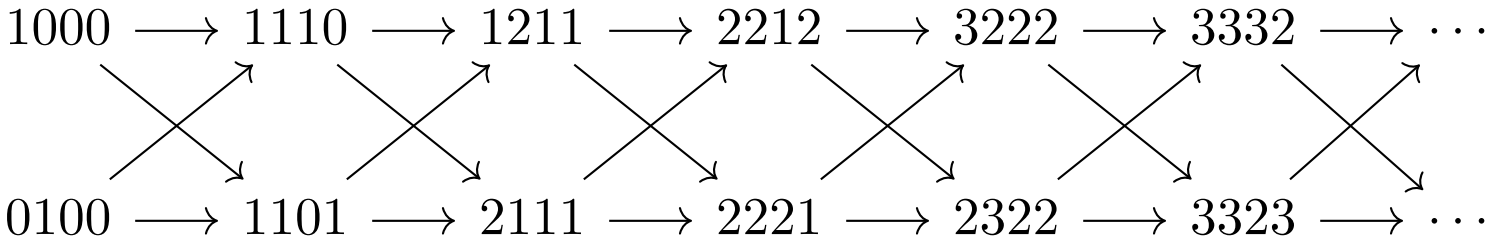

\begin{figure}[ht]
\centering
\RankTwoTube{$\mathcal{T}_a$}{1010}{0101}{2121}{1212}%
\hspace{1cm}%
\RankTwoTube{$\mathcal{T}_b$}{1001}{0110}{2112}{1221}

\begin{tikzpicture}
\node[v] (h1) at (0,0) {$\rho_{p,1}$};
\node[v] (h2) at (0,1) {$\rho_{p,2}$};
\node[v] (h3) at (0,2) {$\rho_{p,3}$};
\node at (0,2.75) {$\vdots$};
\path (0,-0.35);
\foreach \s/\t in {h1/h2, h2/h3}
{
  \draw[->,corto] ([xshift=-3pt]\s.north) -- ([xshift=-3pt]\t.south);
  \draw[->,corto] ([xshift= 3pt]\t.south) -- ([xshift= 3pt]\s.north);
}
\foreach \n in {h1,h2,h3}
{
  \draw[tr,shorten >= 0pt,shorten <= 1pt]
    ([yshift=2pt]\n.east) 
      .. controls +(0.9,0.6) and +(0.9,-0.6) .. 
    ([yshift=-2pt]\n.east);
}    
\node[font=\small] at (0,-0.85) {$\mathcal{T}_p$};
\end{tikzpicture}

\caption{The regular components of $\Gamma(\operatorname{lrel}^2_2(k))$,
with the same conventions as in Figure~2: dashed arrows indicate the
translation $\tau_{\mathcal{L}}$. Top: the two tubes of
rank~$2$, $\mathcal{T}_a$ and $\mathcal{T}_b$. In each of them the two
dotted vertical lines are identified. The regular simple objects lie on
the mouth: $1010=(k,0,k\oplus0,0)$ and $0101=(0,k,0,0\oplus k)$ in
$\mathcal{T}_a$, and $1001=(k,0,0,k\oplus0)$ and
$0110=(0,k,0\oplus k,0)$ in $\mathcal{T}_b$. The vertices with dimension vector $1111$ are, from left to
right, $(k,k,k\oplus0,\Delta)$ and $(k,k,\Delta,0\oplus k)$ in
$\mathcal{T}_a$, and $(k,k,\Delta,k\oplus0)$ and $(k,k,0\oplus k,\Delta)$
in $\mathcal{T}_b$. Bottom: the homogeneous tube $\mathcal{T}_p$
associated with a monic irreducible polynomial $p(t)\neq t$, where
$\rho_{p,s}=(k^n,k^n,\Delta_{k^n},\{(Fy,y)\mid y\in k^n\})$ with
$F=F_n(p^s(t))$ and $n=s\deg p(t)$, so that
$\underline{\dim}\,\rho_{p,s}=s\deg p(t)\,\mathbf{h}$. Each
$\rho_{p,s}$ is fixed by $\tau_{\mathcal{L}}$.}
\label{fig:regular}
\end{figure}
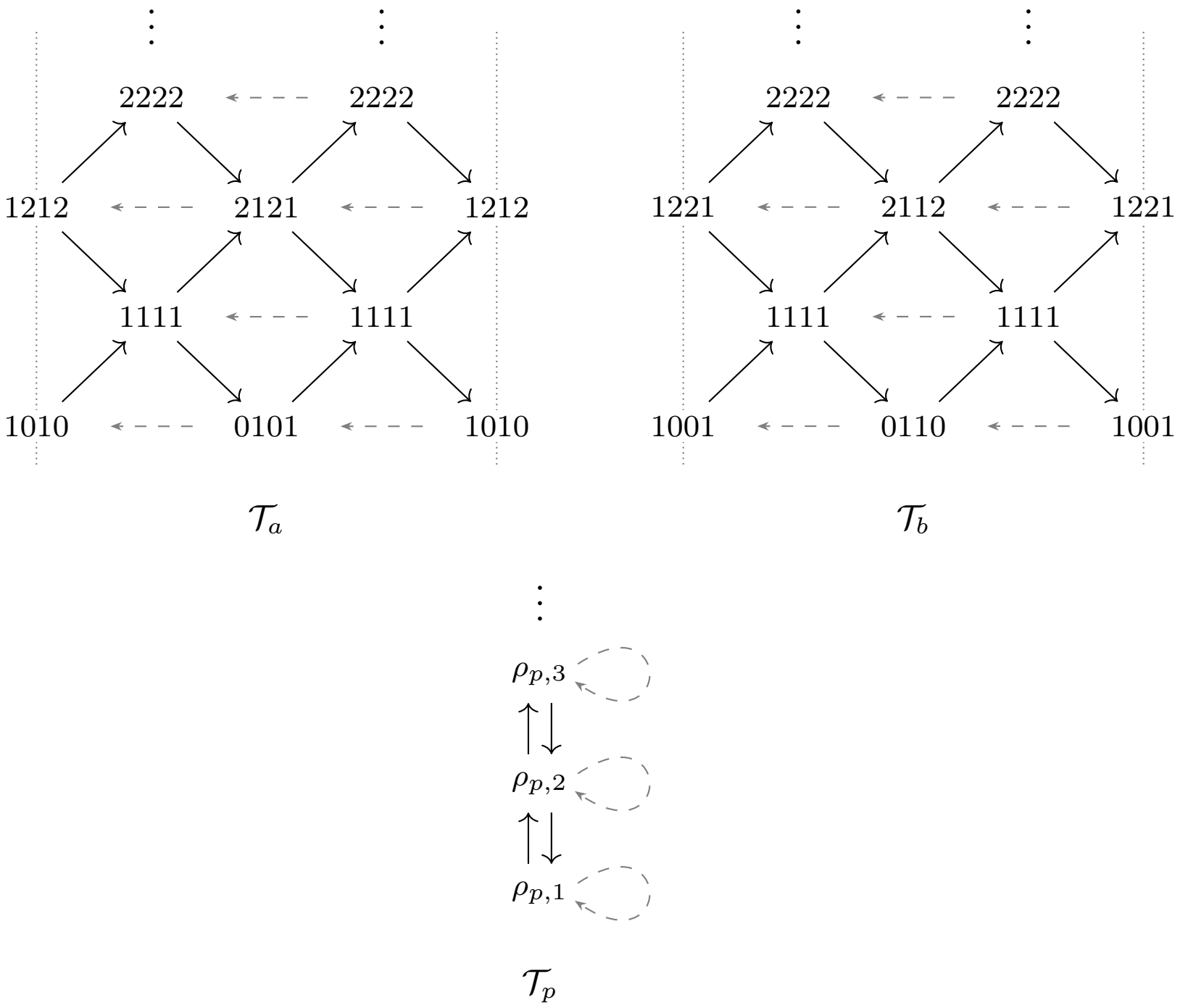

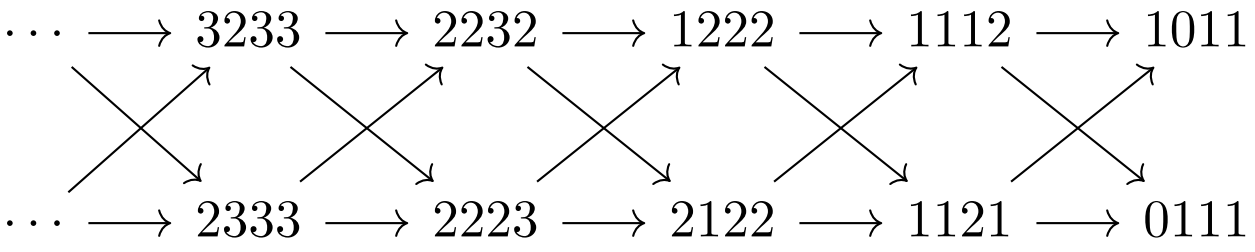
\begin{figure}[ht]
\centering
\begin{tikzcd}[column sep=1.6em, row sep=2.2em]
\cdots \arrow[r] \arrow[dr] &
3233 \arrow[r] \arrow[dr] &
2232 \arrow[r] \arrow[dr] &
1222 \arrow[r] \arrow[dr] &
1112 \arrow[r] \arrow[dr] &
1011 \\
\cdots \arrow[r] \arrow[ur] &
2333 \arrow[r] \arrow[ur] &
2223 \arrow[r] \arrow[ur] &
2122 \arrow[r] \arrow[ur] &
1121 \arrow[r] \arrow[ur] &
0111
\end{tikzcd}
\caption{The preinjective component of $\Gamma(\lreltt)$, with the same
conventions as in Figure~\ref{fig:preproj}. The last two columns are
$\mathfrak{i}_{3},\mathfrak{i}_{4}$ and $\mathfrak{i}_{1},\mathfrak{i}_{2}$, and
$\tau_{\mathcal{L}}$ is the shift by two columns to the left. In $\Gamma(\repSk)$
this component has a further column, formed by $S(3)$ and $S(4)$, with
dimension vectors $0010$ and $0001$, which receives arrows from $1011$ and
$0111$. These two vertices are precisely the ones that disappear in
$\Gamma(\lreltt)$, and with them the meshes ending at $S(3)$ and $S(4)$.}
\label{fig:preinj}
\end{figure}

\begin{nota}
\label{not:types}
In terms of the matrix presentations of Figure~1, the dimension vectors show
that the objects of types III and IV, together with their images under the
symmetries, form the postprojective component, those of types $\mathrm{III}^{*}$
and $\mathrm{IV}^{*}$ form the preinjective component, those of types I and II
lie in the tubes $\mathcal{T}_a$ and $\mathcal{T}_b$, and those of type $0$
lie in the homogeneous tubes. In particular, the objects of type
$\mathrm{IV}^{*}$ have dimension vector $n\mathbf{h}+\mathbf{e}_{4}$ with
$n\geq 1$ and they are precisely the duals of the objects of type $\mathrm{IV}$. 
More precisely, the dual of an object of type $\mathrm{IV}$ with parameter $n$ is a representation of type $\mathrm{IV}^{\ast}$ with parameter $n+1$. The value $n=0$ in type $\mathrm{IV}^{\ast}$ would correspond to $S(4)$, which is not in $\mathcal{D}$.
\end{nota}

\FloatBarrier

\bibliographystyle{plain}
\bibliography{relalineales}

\end{document}